\documentclass[reprint,superscriptaddress,amsmath,amssymb,aps]{revtex4-2-edited}
\usepackage{changepage}
\usepackage{graphicx}
\usepackage{dcolumn}
\usepackage{bm}

\newcommand{\subst}{{\varrho}}

\newcommand{\Sp}{\textrm{Sp}}
\newcommand{\dist}{\textrm{dist}}
\usepackage{xcolor}
\usepackage{caption, ragged2e}
\usepackage{subcaption}
\usepackage{lipsum}
\usepackage{verbatim}
\usepackage{bbm, amsmath}

\makeatletter
\renewcommand\frontmatter@preabstractspace{0pt}
\makeatother

\makeatletter
\renewcommand\@makefntext[1]{\noindent\hbox{\@thefnmark}~#1}
\makeatother

\begin{document}

\preprint{APS/123-QED}
\vspace{-6mm}
\title{Contamination-free resolution of Cantor spectra and magic-angle localization\\in moiré quasicrystals and aperiodic media}

\author{James Chok}
\thanks{\email{james.chok@ed.ac.uk},
Deptartment of Mathematics, University of Edinburgh}
\author{Matthew J. Colbrook}
\thanks{
\email{mjc249@cam.ac.uk}, DAMTP, University of Cambridge
}
\author{Mark Embree}
\thanks{\email{embree@vt.edu}, 
Deptartment of Mathematics, Virginia Tech
}
\author{Jake Fillman}
\thanks{
\email{fillman@tamu.edu}, 
Department of Mathematics, Texas A\&M\vspace{-10mm}
}

\begin{abstract}
Quasicrystalline Hamiltonians host Cantor-like spectra, gaps, and critical states, yet conventional finite-patch diagonalization is often compromised by spectral pollution: spurious eigenvalues absent from the infinite system. We introduce a certified spectral-computation framework for aperiodic media, computing infinite-volume spectra of general Hermitian Hamiltonians with rigorous a posteriori error bounds and without imposing artificial boundaries or artificial periodicity. The method resolves fine spectral features and fractal dimensions universally across aperiodic systems. For twisted Penrose bilayers, angle-resolved certified spectra identify a magic angle at $\theta\approx27.228^\circ$, where ring-worm interference produces twist-controlled confinement. Across one- and two-dimensional quasicrystals, the results show how fractal spectral geometry organizes localization: lower box-counting dimension correlates with larger inverse participation ratio in substitution chains, while dodecagonal tilings exhibit compactly supported and algebraically confined critical modes. The framework also scales to three dimensions, delivering contamination-free, high-resolution spectra for a quasicrystal arising in acoustic metamaterials. Further examples involving quantum walks, continuum superlattices, longer-range hopping, and inhomogeneous magnetic fields demonstrate the broad reach of certified spectral computation as a route to predictive spectral design in aperiodic media.
\vspace{-10mm}
\end{abstract}
\normalsize
\renewcommand{\baselinestretch}{0.86}

\maketitle\vspace{-3mm}

Quasicrystals are aperiodic solids with long-range order and rotational symmetries forbidden in periodic crystals. Since their discovery in the 1980s \cite{Shechtman_Blech_Gratias_Cahn_1984}, they have become relevant to renewable energy, superconducting, high-strength, low-friction, and photonic materials \cite{Kweon2022,Kamiya2018,Liu2022,Yadav2018,Vardeny2013}. Their quasiperiodic order produces distinctive electronic spectra and transport: dodecagonal structures can host nearly flat bands, sharply structured densities of states, and localized resonances \cite{moon2019}, while quasiperiodic spectra often contain gaps and localized states \cite{Kohmoto1986,Sutherland1986,FATK88,Oktel_2021,Koga_2020,Damanik_Embree_Fillman_Mei_2024}. When topologically nontrivial, these gaps can support quantum-Hall-like responses without periodicity \cite{Duncan_Manna_Nielsen_2020_penrose}. Quasicrystals also exhibit rich correlated and wave-transport phenomena, including superconductivity \cite{takemori2020physical,araujo2019conventional,fukushima2023supercurrent}, Kondo screening \cite{andrade2015non}, magnetic transitions \cite{Koga_2020}, and fractal spectra associated with protected transport, localization, and nonlinear optics \cite{bandres_2016,Dean_2013,levi_2011,Vardeny2013}.

\begin{figure}
    \centering\vspace{-4mm}
    \includegraphics[width=\linewidth]{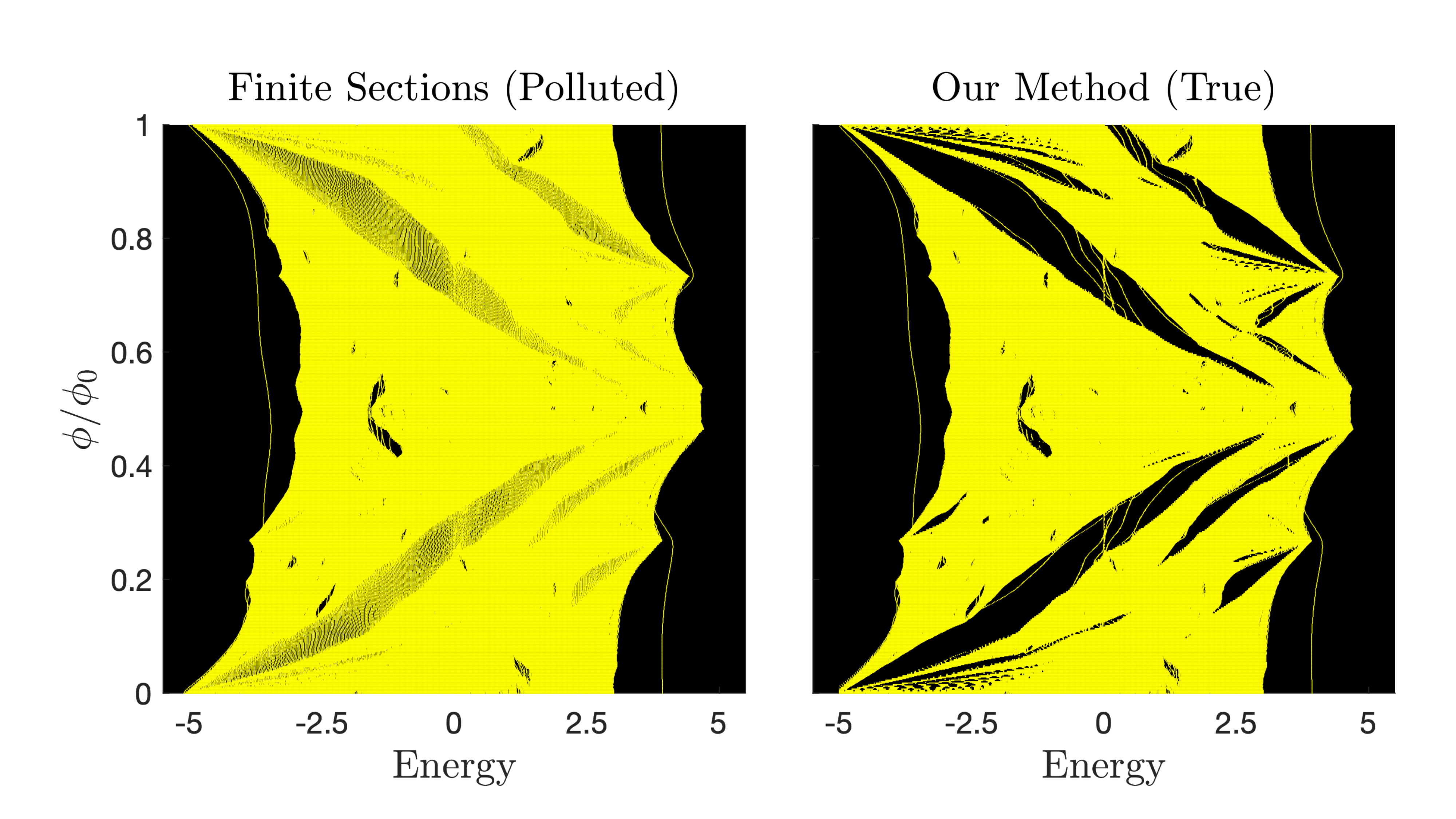}\captionsetup{justification=justified,singlelinecheck=false, width=\linewidth, font=scriptsize}
    \caption{\justifying{Spectrum of a Stampfli-tiling model for twisted bilayer graphene in a uniform magnetic field, plotted versus flux $\phi/\phi_0$. \textit{Left:} finite-section approximation, showing spectral pollution. \textit{Right:} certified spectral enclosure from our method, free of spurious states and resolving intrinsic gaps and fractal spectral structure.}}
    \label{fig:stampfli_spec_and_misc}
    \vspace{-15pt}
\end{figure}

These phenomena are commonly studied by diagonalizing large finite patches of a quasicrystal \cite{Hatakeyama_Kamimura_1987_penrose,Duncan_Manna_Nielsen_2020_penrose}, but boundary truncation often introduces spectral pollution: eigenvalues absent from the infinite system (Fig.~\ref{fig:stampfli_spec_and_misc}). Periodic supercells provide an alternative \cite{noel_2016_rauzy,Hatakeyama_Kamimura_1989_penrose}, but their construction is tiling-dependent and can still produce artificial pseudogaps in the density of states \cite{Jagannathan_2023}. Such uncontrolled errors make it difficult to identify genuine gaps or estimate box-counting dimensions reliably. In the Supplemental Material (S.M.)\nocite{Sut87,BBG91,Damanik2025,Hansen_JAMS,ben2020can,colbrook2022computation,colbrook2022foundations,Okt22,Vidal_Mosseri_2001,abTilingsEncyclopedia,penroseTilingsEncyclopedia,socolar_phd_1987,socolarTilingsEncyclopedia,stampfliTilingsEncyclopedia,Fuchs_Mosseri_Vidal_2018}, we show that supercell spectra can be useful approximants when equipped with an a posteriori error certificate, which our method provides. The same analysis exposes their intrinsic limitations: supercells require compatible cut-and-project data and magnetic-flux commensurability, and are cumbersome or unavailable for inflation-generated tilings such as Stampfli and Socolar, twisted-bilayer models, and nonuniform magnetic fields.

We introduce a certified method for computing spectra of general quasicrystal Hamiltonians without spectral pollution. The convergence theory for the spectral-enclosure construction is developed in the mathematical companion paper~\cite{Colbrook_Embree_Fillman_2024}; here we develop these enclosures as a physics tool for quasicrystalline models. They yield intrinsic gaps, box-counting dimensions, Lebesgue measures, and localization diagnostics for the infinite aperiodic operator itself, rather than for truncated patches or uncontrolled periodic approximants. The method gives convergent, pollution-free spectral computations beyond one dimension and for general quasicrystalline lattices, addressing a long-standing challenge in quasicrystals and aperiodic media \cite{Damanik2015}. It acts as a spectral microscope for aperiodic systems, resolving features that control localization, critical confinement, and twist-angle sensitivity when Bloch theory is unavailable.

We apply the method to several quasicrystalline platforms. For dodecagonal models motivated by twisted bilayer graphene \cite{ahn_2018_graphene} and PI--PEO quasicrystals \cite{Fischer_Exner_Zielske_Perlich_Deloudi_Steurer_Lindner_Forster_2011}, certified magnetic spectra reveal intrinsic Hofstadter-like gap hierarchies and spectral dimensions, free of finite-section artifacts. We show that these systems, realized in soft-matter and metamaterial settings \cite{Chen_Li_Kuo_1988,Hua_Chen_Zhou_Xu_2020,Ishimasa_Nissen_Fukano_1985,Uchida_Horiuchi_1998,Uchida_Horiuchi_2000,Yoshida_Yamada_Taniguchi_1989}, exhibit compactly supported modes and algebraically confined critical states. For twisted Penrose bilayers, the angle-resolved spectrum identifies a new magic angle, $\theta\approx27.228^\circ$, where ring-worm interference confines central modes. The End Matter extends the framework to unitary fiber-optics models, continuum semiconductor-superlattice models, lattice-shaken Haldane-type systems, inhomogeneous magnetic fields, and an acoustic-network model of a 3D quasicrystal, for which we obtain a contamination-free high-resolution spectrum.

\textit{The Models} --- The standard 1D model is a hopping Hamiltonian with aperiodic on-site potential $\{\omega_j\}_{j\in\mathbb{Z}}$:
\begin{eqnarray}\label{eq:one_dim_Hamiltonian}\setlength\abovedisplayskip{5pt}\setlength\belowdisplayskip{5pt}
    H_{\alpha, \omega} = \sum_{j\in\mathbb{Z}}\bigl(|j\rangle\langle j-1| + |j\rangle\langle j + 1|+ \alpha \omega_j|j\rangle\langle j|\bigr) ,
\end{eqnarray}
where $\alpha\geq0$ is the coupling strength. For Fibonacci \cite{Damanik_Gorodetski_Yessen_2016_fib, Jagannathan_2021_fib, Damanik_Embree_Gorodetski_Tcheremchantsev_2008_fib}, Thue--Morse \cite{Cheng_Savit_Merlin_1988, Kolar_Ali_Nori_1991, Bel90}, and period-doubling \cite{macia2020quasicrystals, Damanik2015, BELLISSARD1992} sequences $\{\omega_j\}$, $H_{\alpha, \omega}$ has a fractal spectrum of zero Lebesgue measure for $\alpha>0$. Far less is known for two-dimensional models.

In 2D, we study a single-particle tight-binding Hamiltonian on a quasicrystalline graph in a perpendicular magnetic field. Hopping between vertices carries a Peierls phase $\theta_{j,k}$ \cite{Peierls1933,Hofstadter1976}, giving
$$\setlength\abovedisplayskip{5pt}\setlength\belowdisplayskip{2pt}
H_{\mathbf B}
=
-\sum_{\langle j,k\rangle}
\left(
e^{i\theta_{j,k}}|j\rangle\langle k|
+
e^{-i\theta_{j,k}}|k\rangle\langle j|
\right),
$$
where $\theta_{k,j}=-\theta_{j,k}$. With on-site terms absent, the spectrum is governed solely by quasicrystalline geometry and magnetic flux, in contrast to Eq.~\eqref{eq:one_dim_Hamiltonian} \cite{Jagannathan_Duneau_2024}.

For moiré platforms, we model a twisted bilayer Penrose quasicrystal by exponentially coupled tight-binding layers \cite{Bistritzer2011,DazReynoso2024}. Let $|j,\ell\rangle$ denote a localized orbital at vertex $j$ in layer $\ell\in\{\mathrm{bot},\mathrm{top}\}$. We take
\begin{gather*}\label{eq:twisted_penrose}\setlength\abovedisplayskip{5pt}\setlength\belowdisplayskip{2pt}
H = -\left(H_{\mathrm{bot}}+H_{\mathrm{top}}\right)+T+T^*,\,\,\,\,H_{\ell} = \sum_{\langle j,k\rangle_\ell}|j,\ell\rangle\langle k,\ell|,\\
T = \sum_{j,m} e^{-|r_{jm}(\theta)|/0.1}
|j,\mathrm{bot}\rangle\langle m,\mathrm{top}|,
\end{gather*}
where $\langle j,k\rangle_\ell$ denotes nearest-neighbor pairs within layer $\ell$, $r_{jm}(\theta)$ is the three-dimensional displacement between opposite-layer sites after relative twist $\theta$, and $T^*$ denotes the adjoint of $T$.

\begin{figure}[t]
    \centering
    \includegraphics[width=1\linewidth]{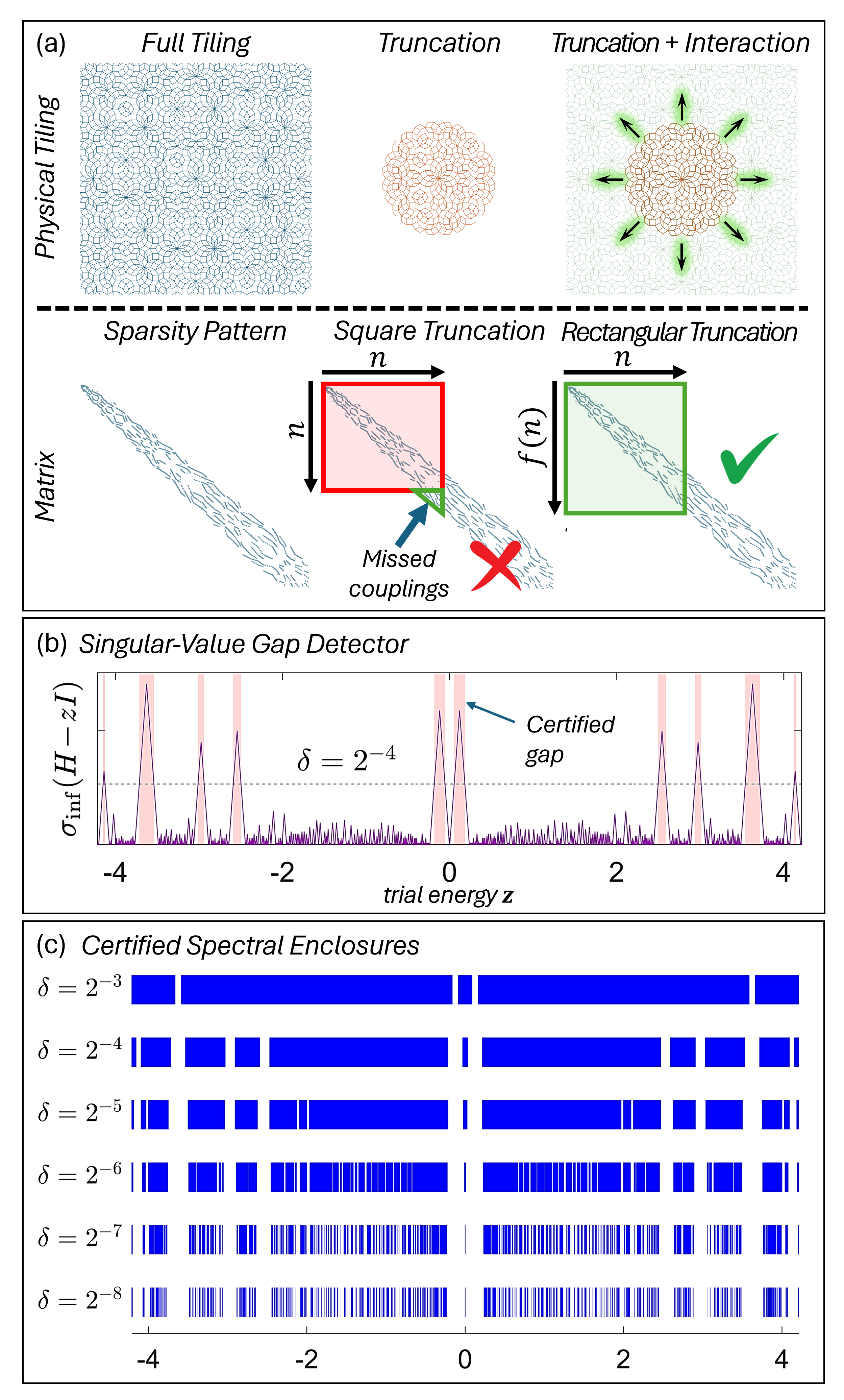}
    \captionsetup{justification=justified,singlelinecheck=false, width=\linewidth, font=scriptsize}
    \caption{\justifying{Schematic of the certified spectral algorithm. 
(a) Square finite sections impose artificial boundaries and can generate spectral pollution; rectangular residual tests instead evaluate $(H-zI)u$ on all sites coupled to the trial support. 
(b) Singular-value gap test: for Hermitian finite matrices, $z\in\Sp(H)$ if and only if $\sigma_{\inf}(H-zI)=0$, while for self-adjoint infinite operators $\sigma_{\inf}(H-zI)=\dist(z,\Sp(H))$. A positive lower bound therefore certifies separation from the spectrum. 
(c) Scanning a $\delta$-mesh removes energies certified to lie outside the spectrum, leaving an enclosure with a posteriori error $E_{\delta,n}$. Refining $n$ and $\delta$ yields pollution-free approximations of the aperiodic spectrum.}}
    \label{fig:Compspec_figure}
\end{figure}

\begin{figure}[t]
    \centering
    \includegraphics[width=0.7\linewidth]{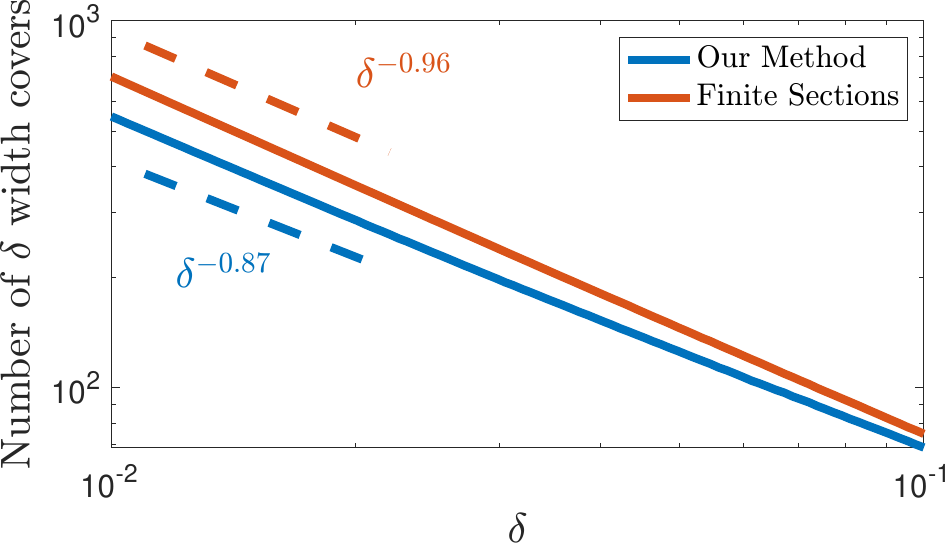}
    \captionsetup{justification=justified,singlelinecheck=false, width=\linewidth, font=scriptsize}
    \caption{\justifying{Box-counting dimension of the Stampfli-tiling spectrum: finite sections versus certified enclosures. Spectral pollution prevents finite sections from reaching a stable scaling regime, whereas our method yields controlled estimates from pollution-free spectra.}}
    \label{fig:box_dim_scaling}
\end{figure}

\textit{Methods} ---
Many of these spectra are fractal, and our algorithm is naturally compared with the construction of the Cantor set. At scale $n$, it produces a finite union of intervals $\Gamma_n$ such that the spectrum
$\Sp(H)\subseteq \Gamma_n$; as $n$ increases, these certified enclosures converge to the true spectrum.

The core test, illustrated in Fig.~\ref{fig:Compspec_figure}, is based on singular values. In finite dimensions, a real number $z$ is an eigenvalue of a Hermitian matrix $H$ if and only if $H-zI$ is singular, equivalently
$
\sigma_{\inf}(H-zI)=
\inf_{\|u\|=1}\|(H-zI)u\|=0,
$
where $\sigma_{\inf}$ is the smallest singular value.
For a self-adjoint operator, $
\sigma_{\inf}(H-zI)
=
\dist(z,\Sp(H)).
$
Thus singular values provide a gap detector: a positive lower bound certifies that $z$ lies outside the spectrum, while a small value places $z$ close to it.

For an infinite quasicrystal, finite-patch diagonalization imposes artificial boundaries and can create spurious gap eigenvalues. We instead use \textit{rectangular} residual tests. Fixing an enumeration of vertices, trial states are supported on the first $n$ sites, while the residual $(H-zI)u$ is evaluated on the enlarged set of $f(n)$ sites containing all couplings from that support:
$
\Phi_n(z,H)
=
\sigma_{\inf}\!\left(P_{f(n)}(H-zI)P_n^*\right).
$
Here $P_n^*$ embeds the $n$-site trial space into the full Hilbert space, and $P_{f(n)}$ projects the residual onto the enlarged patch. For finite-range hopping, choosing $f(n)>n$ to include the interaction halo gives
$
\Phi_n(z,H)\downarrow \dist(z,\Sp(H)).
$
Thus, with the certified error bound supplied by the method, energies whose error remains bounded away from zero are excluded as gaps; the remaining energies form a spectral enclosure at the chosen resolution.

For a mesh $G_{\delta,n}$ of size $\delta$ spanning $[-n,n]$, we scan trial energies $z$ and remove intervals certified to lie outside the spectrum, leaving an enclosure $\Gamma_{\delta,n}$. On the retained grid points $\Gamma_{\delta,n}\cap G_{\delta,n}$, we report the a posteriori error
$
E_{\delta,n}
=
\max_{z\in \Gamma_{\delta,n}\cap G_{\delta,n}}
\Phi_n(z,H).
$
Thus every retained energy lies within \(E_{\delta,n}\) of the infinite-system spectrum. Increasing $n$ and decreasing $\delta$ yields pollution-free spectral approximations with controlled resolution. Details of the convergence hierarchy, and of the box-counting-dimension and Lebesgue-measure computations, are given in the S.M. We use floating point arithmetic in this paper; the algorithms could be implemented with interval arithmetic.

Fig.~\ref{fig:box_dim_scaling} illustrates the need for certified spectra when estimating box-counting dimensions. Spectral pollution in finite-patch diagonalization distorts the scaling window and can produce misleading slopes in log-log plots. Our method instead provides spectral enclosures certified at resolution $\delta$, excluding artificial components and stabilizing the scaling regime needed for reliable fractal-dimension estimates.

\begin{figure}[t]
    \centering
    \includegraphics[width=0.44\textwidth]{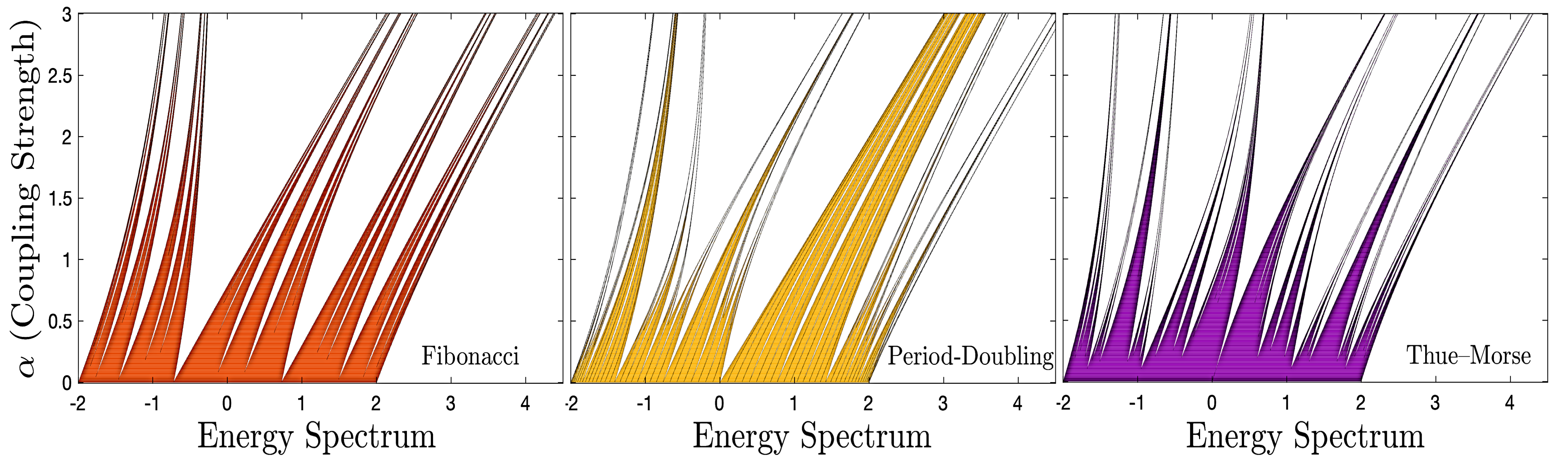}
    \captionsetup{justification=justified,singlelinecheck=false, width=\linewidth, font=scriptsize}
    \caption{\justifying{Certified spectra of one-dimensional quasicrystal Hamiltonians versus coupling strength $\alpha$ for Fibonacci (left), period-doubling (middle), and Thue--Morse (right) potentials. Increasing $\alpha$ opens a hierarchy of gaps and produces increasingly fragmented, Cantor-like spectra. For similar illustrations, see \cite{Damanik2015,Puelz2015}.}}
    \label{fig:fib_doub_thue_spectrum}
    \includegraphics[width=0.3\textwidth]{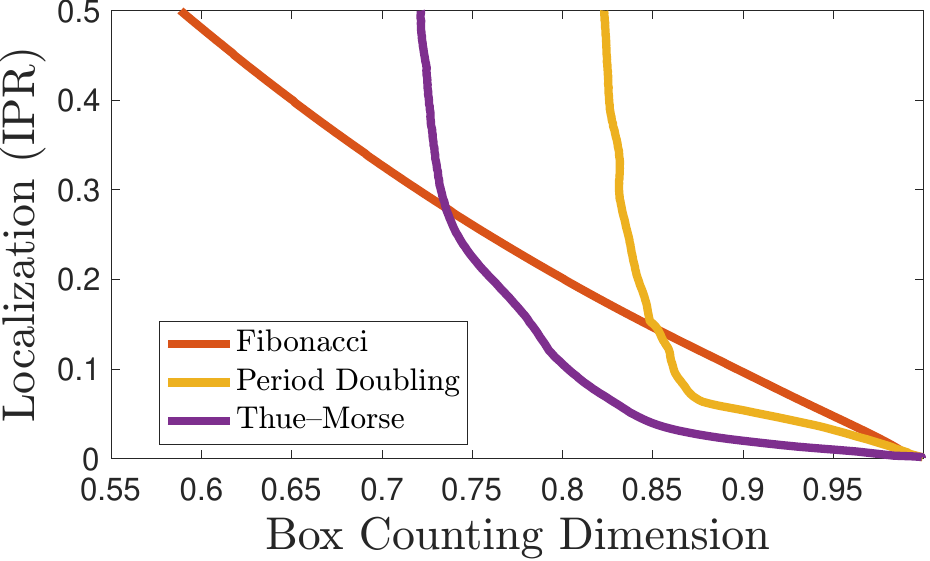}
    \captionsetup{justification=justified,singlelinecheck=false, width=\linewidth, font=scriptsize}
    \caption{\justifying{Spectral geometry versus localization in one-dimensional quasicrystals. The maximal inverse participation ratio, $\mathrm{IPR}_{\max}$, computed from finite-truncation eigenvectors, is plotted against the box-counting dimension of the certified spectrum for Fibonacci, period-doubling, and Thue--Morse chains. Lower spectral dimension correlates with stronger real-space confinement.}}
    \label{fig:ipr_box_counting}
    \includegraphics[width=0.85\linewidth]{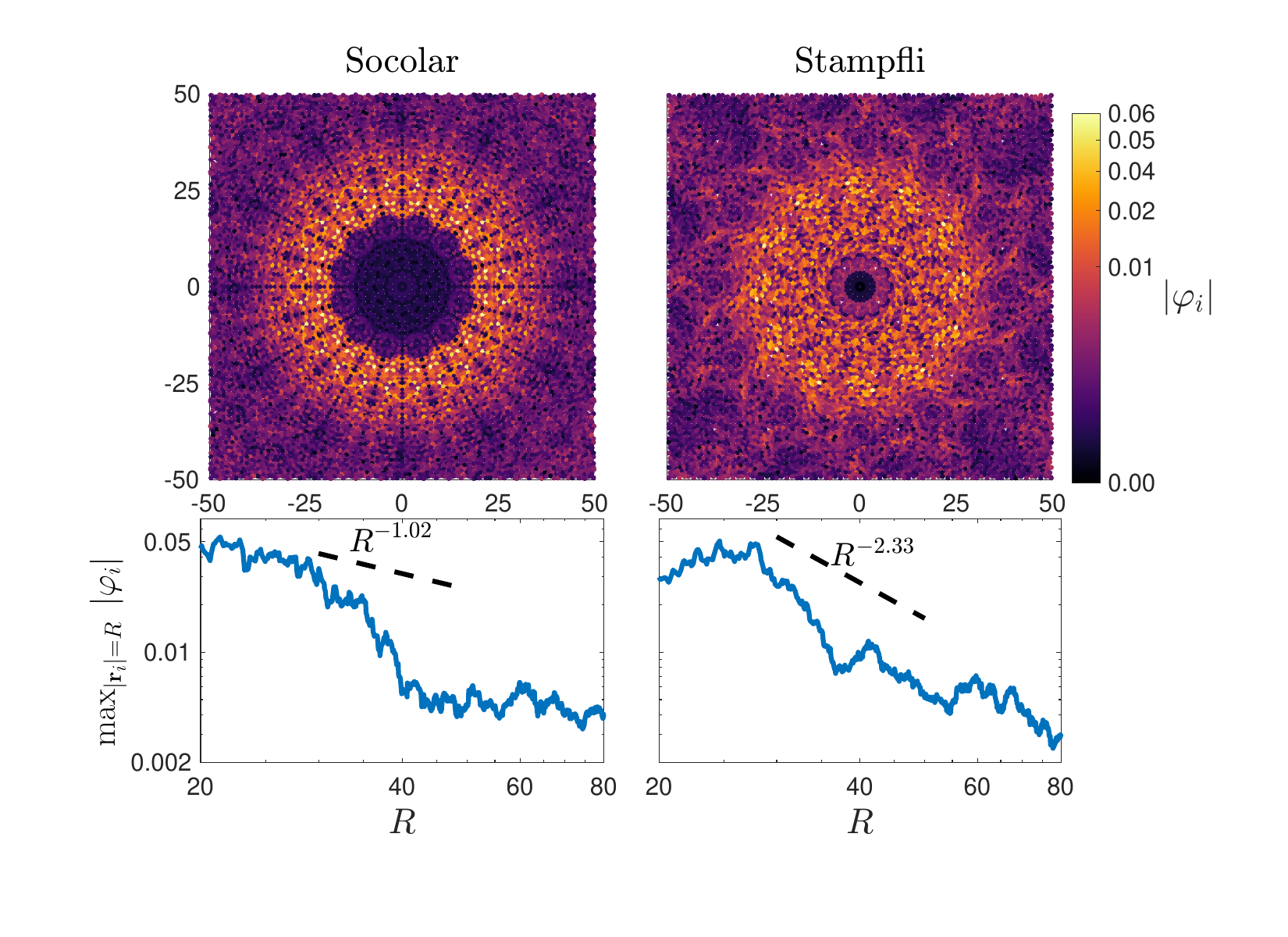}
    \vspace*{-7pt}
    \captionsetup{justification=justified,singlelinecheck=false, width=\linewidth, font=scriptsize}
    \caption{\justifying{Algebraically confined modes in the Socolar (left) and Stampfli (right) tilings. 
\textit{Top:} spatial amplitude $|\varphi_i|$, showing long-range power-law tails. 
\textit{Bottom:} angularly averaged radial decay,
$\smash{\langle |\varphi_i| \rangle_{|\mathbf r_i|=R}\sim R^{-\alpha}}$, with exponents $\alpha\approx1.02$ and $2.33$, respectively. 
Normalized residual tests under increasing rectangular truncations, described in the S.M., certify spectral proximity of the approximate eigenvalues.}\label{fig:socolar_stampfli_local_decay}}
\end{figure}

\textit{1D Quasicrystals} --- Fig.~\ref{fig:fib_doub_thue_spectrum} shows the certified, pollution-free spectra of three one-dimensional quasicrystals versus coupling strength. In each case the spectrum forms a Cantor-like set with a hierarchy of gaps for $\alpha>0$. For fixed coupling, Fig.~\ref{fig:ipr_box_counting} compares the box-counting dimension with the maximal inverse participation ratio,
$$\setlength\abovedisplayskip{5pt}\setlength\belowdisplayskip{2pt}
    \mathrm{IPR}_{\max}
=
\max_m \sum_i |\psi_i^{(m)}|^4\big/{\big(\sum_i |\psi_i^{(m)}|^2\big)^2},
$$
where $\psi^{(m)}$ are eigenvectors of finite truncations of $H_{\alpha,\omega}$.

This figure reveals an inverse correlation between spectral fractal dimension and wavefunction localization: more fragmented spectra have lower box-counting dimension and larger IPR, while spectra closer to interval-like sets have smaller IPR. Since IPR measures real-space confinement, this provides a transport-relevant spectral diagnostic, consistent with experimental links between fractal dimension and dynamical spreading \cite{Shimasaki2024}.

\begin{figure}[t]
    \centering
    \includegraphics[angle=-90, width=0.95\linewidth]{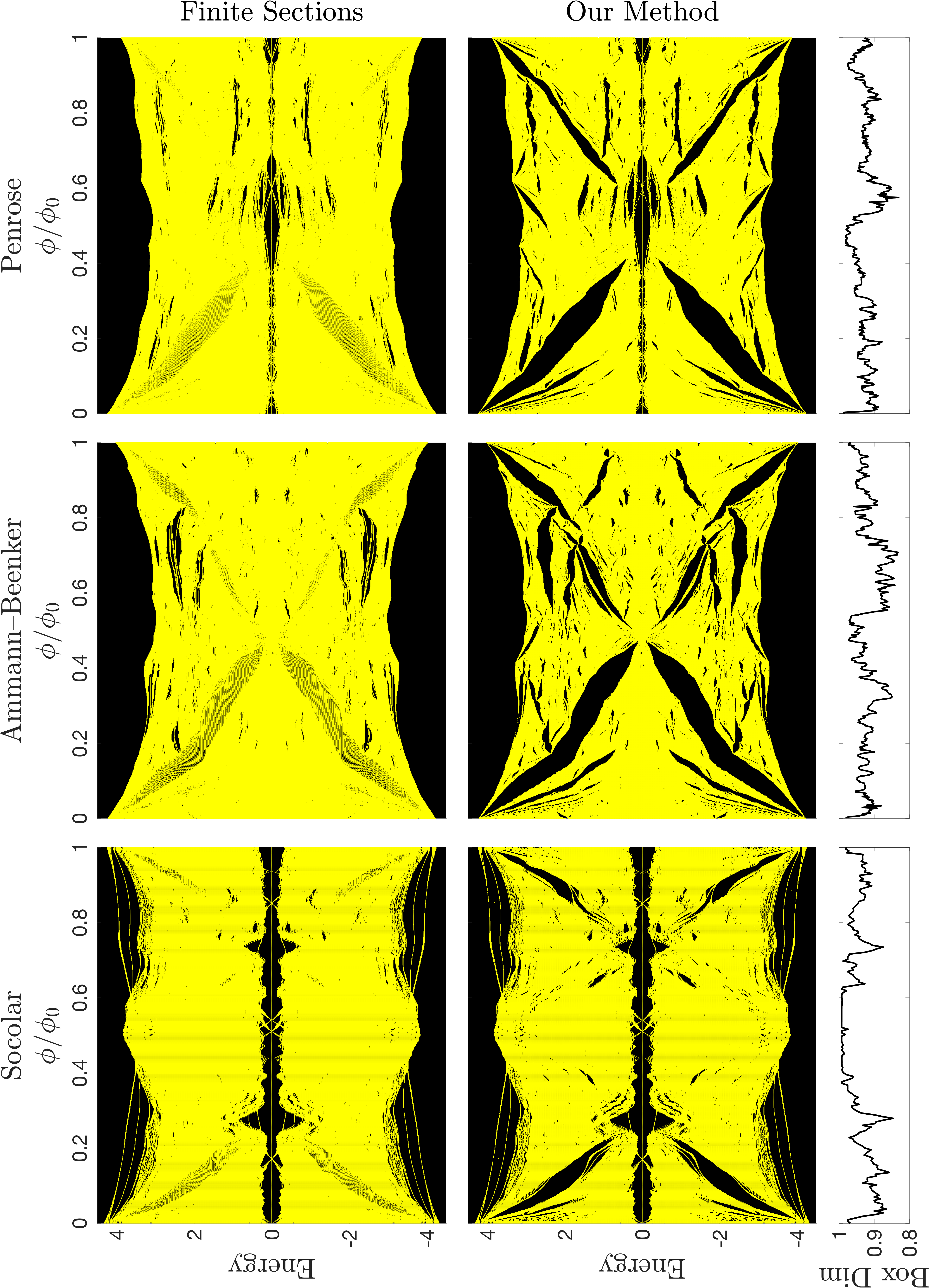}
    \captionsetup{justification=justified,singlelinecheck=false, width=\linewidth, font=scriptsize}
    \caption{\justifying{Magnetic spectra of Socolar (left), Ammann--Beenker (middle), and rhombic Penrose (right) tilings versus flux $\phi/\phi_0$. 
\textit{Top:} finite-section approximations, showing boundary-induced spectral pollution. 
\textit{Middle:} certified spectral enclosures from our method, resolving intrinsic gap structure. 
\textit{Bottom:} box-counting dimension of the certified spectra versus flux, quantifying spectral fractality. A periodic-supercell comparison for a modified Ammann--Beenker magnetic Hamiltonian, together with singular-value certification of the supercell eigenvalues, is given in the S.M.}}
    \label{fig:penrose_ab_socolar}
\end{figure}

\textit{2D Quasicrystals} ---
Fig.~\ref{fig:socolar_stampfli_local_decay} identifies critical states in the Socolar and Stampfli tilings, whose amplitudes decay algebraically with radius,
$|\varphi_i|\sim R_i^{-\alpha}$, with $\alpha\approx1.02$ and $\alpha\approx2.33$, respectively. The construction and validation of compactly supported modes and algebraically decaying approximate eigenstates are described in the S.M.; in both cases the key diagnostic is the normalized residual: zero for exact compact modes and controlled for approximate modes. Small residuals certify spectral proximity, but alone do not establish bulk localization or convergence to a fixed eigenfunction. These states are neither extended nor exponentially localized, but power-law confined, consistent with the underlying fractal spectral structure. Fig.~\ref{fig:penrose_ab_socolar} shows Hofstadter-like spectra for the rhombic Penrose and Ammann--Beenker tilings in a uniform magnetic field, agreeing with previous computations \cite{Hatakeyama_Kamimura_1989_penrose,Duncan_Manna_Nielsen_2020_penrose} and validating the proposed method. Figs.~\ref{fig:stampfli_spec_and_misc} and \ref{fig:penrose_ab_socolar} compare the Stampfli and Socolar spectra with finite-section calculations: finite patches generate spurious eigenvalues that obscure gaps, whereas our certified enclosures remain free of artificial states.

A comparison with periodic supercells, presented in the S.M. for a modified Ammann--Beenker approximant, shows that the periodic eigenvalues move closer to the infinite quasiperiodic spectrum as the supercell order increases. Our singular-value test supplies the missing a posteriori error scale, which is needed to distinguish resolved gaps and box-counting slopes from finite-period artifacts.

\begin{figure}[t]
    \centering
    \includegraphics[width=0.7\linewidth]{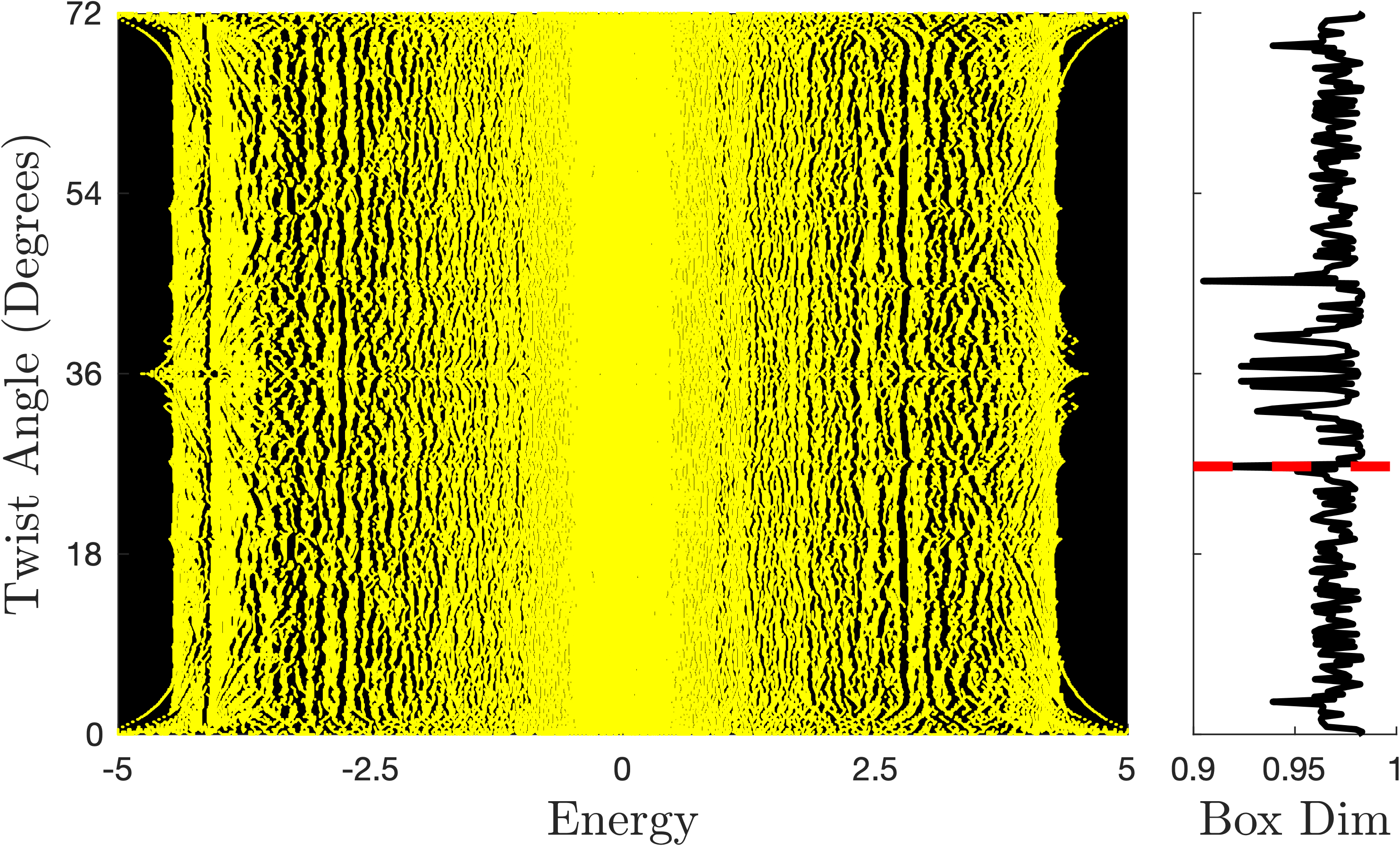}
    \captionsetup{justification=justified,singlelinecheck=false, width=\linewidth, font=scriptsize}
    \caption{\justifying{Angle-resolved certified spectrum and box-counting dimension of the twisted rhombic Penrose bilayer. 
\textit{Left:} energy spectrum versus twist angle $\theta\in[0,72^\circ]$, corresponding to one fivefold angular period. 
\textit{Right:} box-counting dimension versus $\theta$, with a dip near the straight-worm angle $\theta=36^\circ$ and a pronounced minimum at the ring-worm angle $\theta\approx27.228^\circ$ (red line).}}
\label{fig:twisted_penrose_spec_box}
\end{figure}

\begin{figure}[t]
    \centering
    \includegraphics[width=0.75\linewidth]{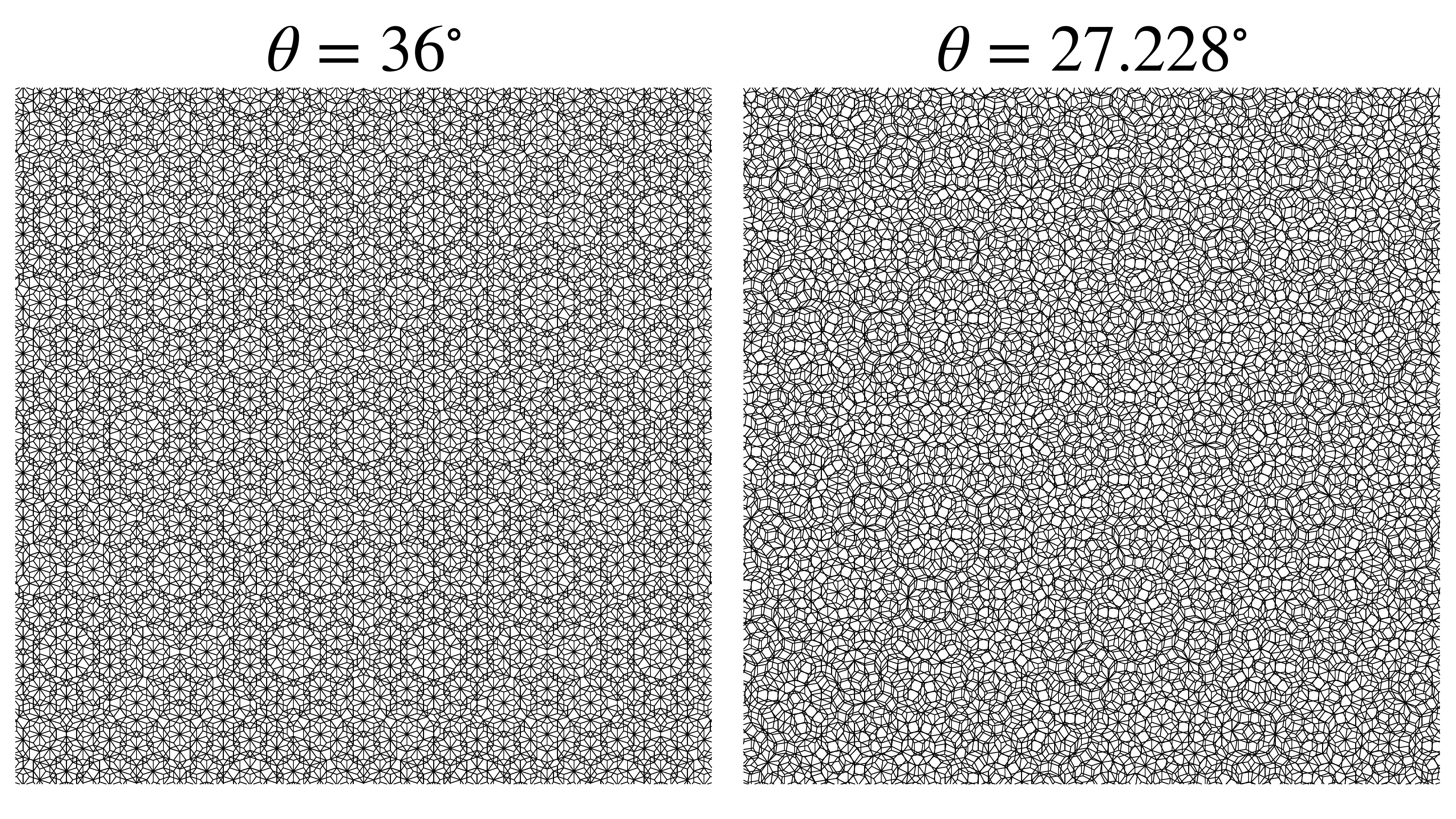}
    \captionsetup{justification=justified,singlelinecheck=false, width=\linewidth, font=scriptsize}
    \caption{\justifying{Moiré geometry of the twisted Penrose bilayer at special angles. 
\textit{Left:} at the straight-worm angle $\theta=36^\circ$ identified in \cite{DazReynoso2024}, interference lines form extended quasi-one-dimensional channels along fivefold directions. 
\textit{Right:} at $\theta\approx27.228^\circ$, the lines close into concentric ring-worms surrounding a central star-worm domain. }}
    \label{fig:twisted_penrose_lattice}
\end{figure}

\begin{figure}[t]
    \centering
    \includegraphics[width=1\linewidth]{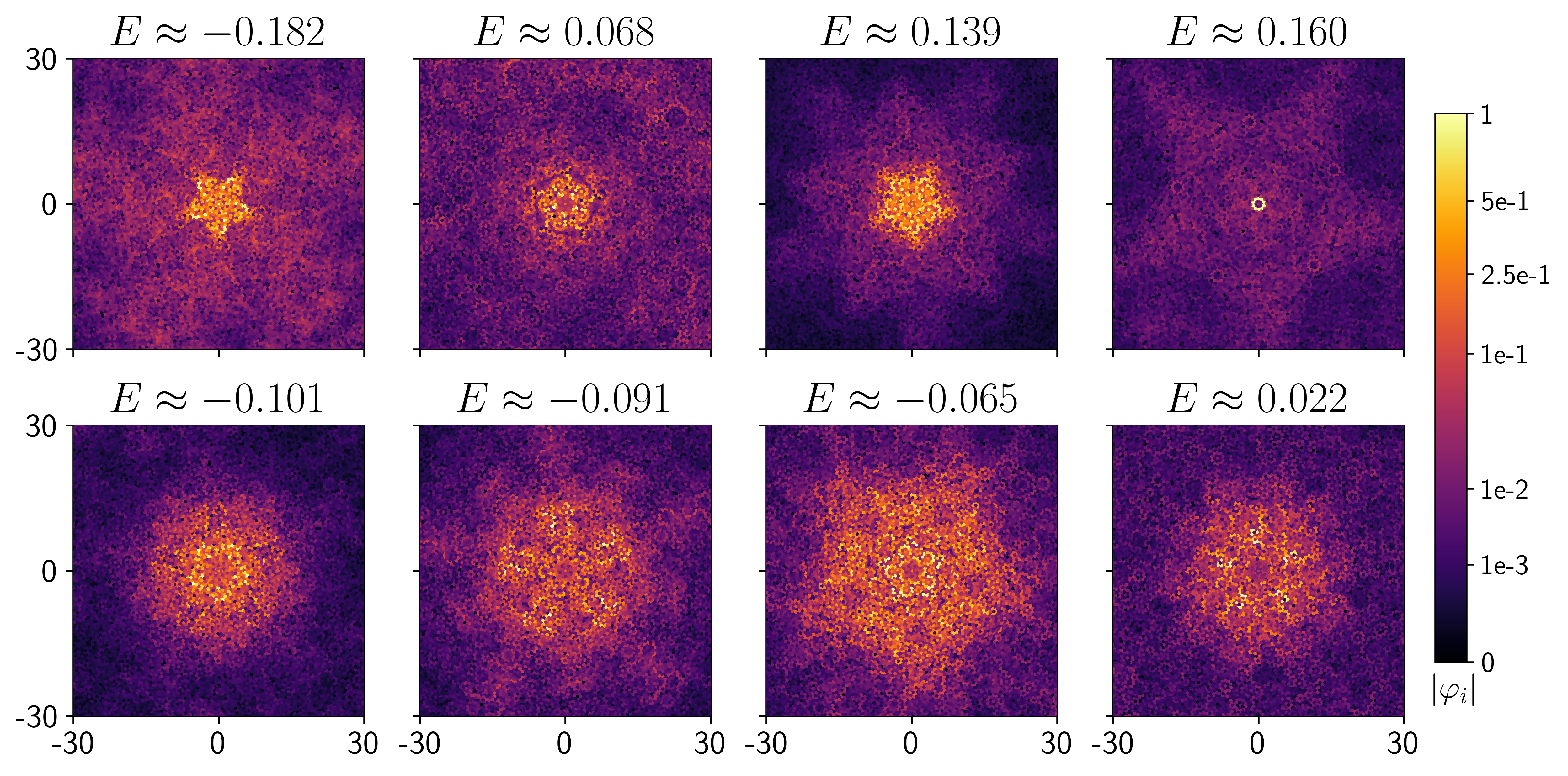}
    \captionsetup{justification=justified,singlelinecheck=false, width=\linewidth, font=scriptsize}
    \caption{\justifying{Mode confinement in the twisted Penrose bilayer at $\theta\approx27.228^\circ$. 
\textit{Top:} modes resonant with the surrounding ring-worms, producing strong confinement in the central star-worm region. 
\textit{Bottom:} modes that weakly leak through the ring-worm barrier while remaining concentrated near the center.}}
    \label{fig:twisted_penrose_eigen}
\end{figure}

\textit{Moiré materials} --- Fig.~\ref{fig:twisted_penrose_spec_box} shows the certified spectrum and its box-counting dimension for the twisted Penrose bilayer as functions of $\theta\in[0,72^\circ]$. At $\theta=0$, the aligned layers form strongly coupled vertical dimers, giving the largest bandwidth. Near $\theta=36^\circ$, worm interference lines appear \cite{DazReynoso2024}; the associated strongly coupled Fibonacci chains transfer spectral weight to larger $|E|$, producing an outward flare of the spectral edges. Across the angle range, the spectrum remains fractal, with dimension close to $0.98$ and fluctuations at special twists. The most pronounced dip occurs at
$\theta\approx\arccos[\tau^4/(6\tau-2)]\approx27.228^\circ$, where $\tau=(1+\sqrt5)/2$; there, local interlayer hybridization is enhanced while the spectrum becomes sparser.

Fig.~\ref{fig:twisted_penrose_lattice} compares the lattice geometry at $\theta=36^\circ$, where worm lines appear, and at $\theta\approx27.228^\circ$, where ring-worm structures form. The corresponding modes in Fig.~\ref{fig:twisted_penrose_eigen} show both strong confinement, with amplitudes concentrated in the central star-worm region, and weak leakage through the surrounding ring-worm barriers. These states indicate that ring-worms partition the quasicrystal into weakly connected domains. The dip in box-counting dimension at $\theta\approx27.228^\circ$ therefore coincides with a twist-controlled confinement mechanism. This suggests a spectral criterion for magic angles in aperiodic moiré systems: special twists are identified by certified changes in fractal dimension and localization, rather than by Bloch-band flattening.

\textit{Discussion} ---
The central result is a certified spectral microscope for analyzing aperiodic Hamiltonians. Instead of diagonalizing finite patches and relying on their eigenvalues to approximate the thermodynamic limit, the method computes spectral enclosures for the infinite operator with a posteriori error control. This tool enables reliable extraction of gaps, box-counting dimensions, Lebesgue measures, and localization diagnostics across tilings, magnetic fields, twist angles, and dimensions, without boundary-induced contamination.

Across these examples, certified spectra reveal quantitative links between fractal spectral geometry and confinement. In one dimension, lower box-counting dimension correlates with larger $\mathrm{IPR}_{\max}$. In two-dimensional dodecagonal tilings, the spectra reveal compactly supported modes and algebraically confined critical states. In twisted Penrose bilayers, a sharp box-counting-dimension feature at $\theta\approx 27.228^\circ$ revealed ring-worm barriers and central confinement. This provides a model-agnostic route from twist angle to localization-relevant spectral structure in moiré systems, including aperiodic settings where Bloch bands are unavailable. Together, these results show that spectral geometry provides a quantitative design principle for localization and critical confinement in aperiodic media.

More generally, the lattice-independent formulation enables systematic studies across broad classes of quasicrystalline tilings and Hamiltonians, including on-site potentials and magnetic perturbations. Magnetic fields, which are technically cumbersome in aperiodic geometries despite their central role in lattice and fractal systems \cite{dey2020dice,Li2008square,Ikegami2024honeycomb,kane2005qhe,tse2011prb,Osseweijer2024gasket}, can be incorporated directly while retaining rigorous spectral certification. The End Matter (Fig.~\ref{fig:other_examples}) illustrates this flexibility through single-photon quantum walks, semiconductor superlattices, an acoustic-network 3D quasicrystalline analog of a third-order topological insulator, lattice-shaking-induced next-nearest-neighbor hopping, and spatially varying magnetic fields.

In sum, certified spectral computation turns quasicrystal numerics from qualitative finite-approximant pictures into quantitative physical statements about the infinite aperiodic operator. By eliminating spectral pollution and providing error control for gaps, spectral dimensions, and Lebesgue measures, the framework establishes certified spectral geometry as a design principle for electronic, photonic, acoustic, and cold-atom quasicrystals with twist, magnetic flux, longer-range hopping, or spatially varying fields.

We thank Jean-No\"el Fuchs for providing code for Ammann--Beenker supercell approximations from~\cite{Fuchs_Mosseri_Vidal_2018}, which we used in experiments in the S.M.\ \ Jake Fillman was supported in part by National Science Foundation grant DMS 2513006 and Simons Foundation MPS-TSM grant 00013720.

\bibliography{apssamp}

\section*{End Matter}

\begin{figure*}
\centering
\includegraphics[width=1\textwidth]{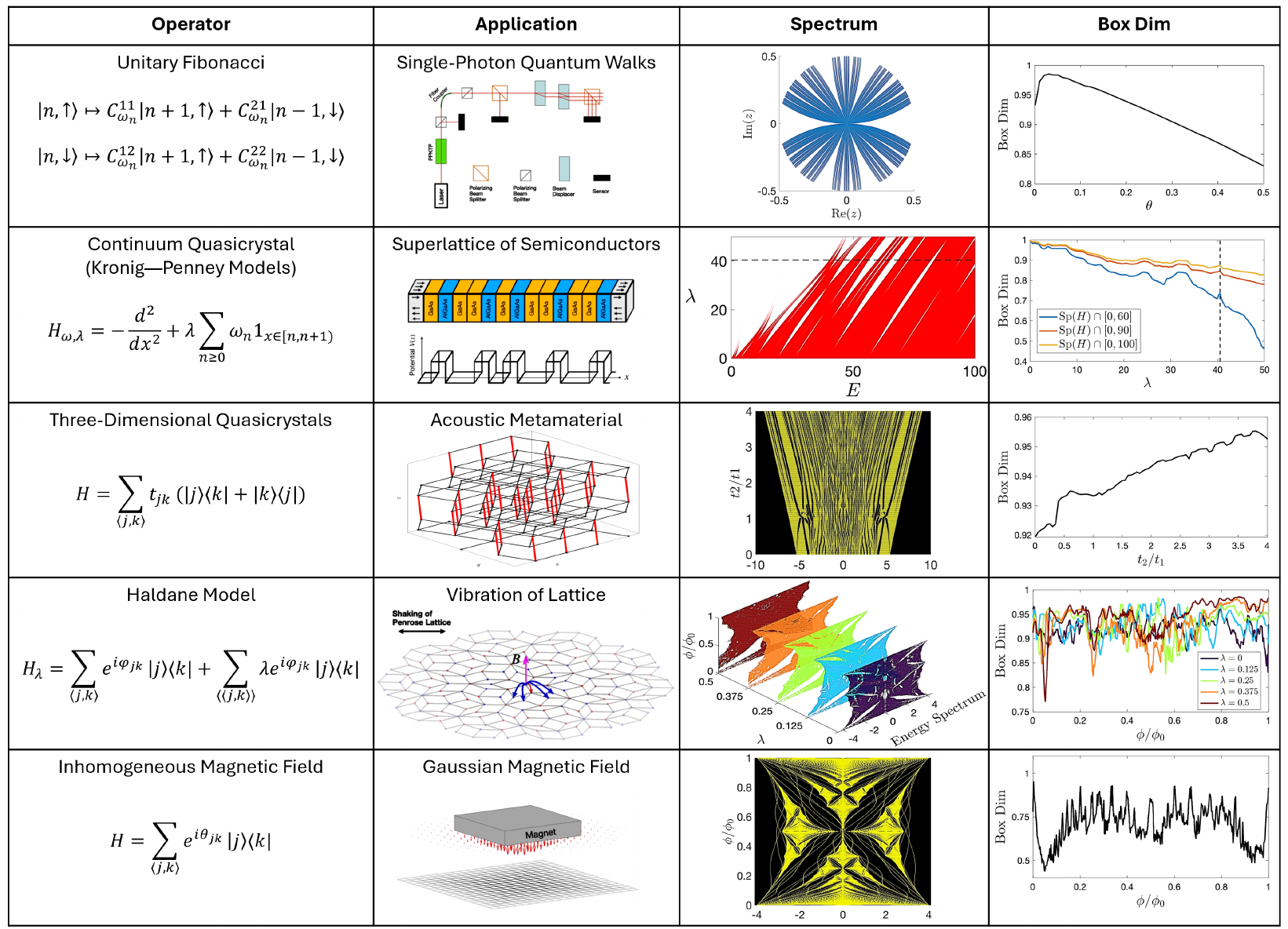}
\captionsetup{justification=justified,singlelinecheck=false, width=\linewidth, font=scriptsize}
\caption{\justifying{Stress tests of the certified spectral framework beyond nearest-neighbor quasicrystal Hamiltonians: unitary quantum walks, continuum superlattices, a three-dimensional Rauzy acoustic network, Haldane-type longer-range hopping, and nonuniform magnetic fields. In each case the method resolves spectral structure and box-counting dimension without finite-section pollution.}}
\label{fig:other_examples}
\end{figure*}

Fig.~\ref{fig:other_examples} stress-tests the proposed spectral-enclosure framework. Rather than separate case studies, these examples show that unitary models, continuum operators, longer-range hopping, nonuniform magnetic fields, and three-dimensional systems can be treated within a single certified spectral approach.

The first row of Fig.~\ref{fig:other_examples} shows the unitary Fibonacci operator, motivated by quantum walks, metal--insulator transitions, and topological transport in aperiodic media
\cite{Damanik2024isingmodel,Damanik2016quantumwalks,lin2025observationmetalinsulator,Cedzich2023,Ribeiro2004quantumrandomwalk}. The application illustration is inspired by \cite{lin2025observationmetalinsulator}. For each coin angle $\vartheta$, spectral points $e^{i\varphi}\in\Sp(U_\vartheta)$ are plotted at radius $\rho=\vartheta$, producing a spectral fan. The spectrum forms Cantor subsets of the unit circle, with spectral bundles separated by angular gaps. As $\vartheta$ increases, these gaps split and widen, indicating stronger fragmentation under Fibonacci modulation of the coin. The box-counting dimension is close to one for weak modulation; after a small initial rise, it decreases monotonically, showing a crossover from broad spectral arcs to a thinner Cantor set.

The second row shows the continuum Kronig--Penney quasicrystal \cite{Damanik2013Continuum,DEFGM}. At $\lambda=0$ the model reduces to a free particle on the half-line; as $\lambda$ increases, $\Sp(H_{\omega,\lambda})\cap[0,100]$ fragments into narrow components separated by gaps. A gap closing near $\lambda\approx40.5$ (dashed line) merges two large components and reorganizes the spectrum. The local box-counting dimension of $\Sp(H_{\omega,\lambda})\cap[0,E_{\max}]$, computed for $E_{\max}=60,90,100$, approaches $1$ as higher energies are included and shows a jump at the same $\lambda$, indicating that macroscopic gap rearrangements are encoded in the spectrum's fractal geometry.

The third row shows a nearest-neighbor tight-binding Hamiltonian on the isometric 3D Rauzy tiling \cite{xue_yang_liu_2019},
$$\setlength\abovedisplayskip{5pt}\setlength\belowdisplayskip{5pt}
H=\sum_{\langle j,k\rangle} t_{jk}
\left(|j\rangle\langle k|+|k\rangle\langle j|\right),
\,\,\,
t_{jk}=
\begin{cases}
t_2, & \mathbf r_j-\mathbf r_k\parallel \mathbf v;\\
t_1, & \text{otherwise};
\end{cases}
$$
for a fixed direction $\mathbf v$, with $t_1=1$. Bonds parallel to $\mathbf v$ are strong when $t_2>t_1$, while all others are weak. This gives a quasicrystalline analog of the anisotropic diamond-lattice model used to realize third-order topological insulators in acoustic metamaterials, where strong bonds form dimers along a high-symmetry direction. This dimerization competes with quasiperiodic order: the strong-bond network is long-range ordered but nonperiodic. Varying $t_2/t_1$ produces a fractal, Hofstadter-like spectrum in which a wedge opens and fills with dense bands that split and recombine into a hierarchy of gaps. Thus, rather than forming a single bulk gap, the Rauzy spectrum remains highly fragmented across the range shown. Across the full spectrum, the box-counting dimension remains high, $\approx0.92$--$0.96$, indicating a thick Cantor spectrum. The Rauzy analog of the acoustic higher-order-insulator model therefore retains dense bulk resonances and a fractal gap hierarchy even deep in the dimerized regime. Putative third-order corner modes in finite samples must be interpreted against this critical non-Bloch bulk background, rather than within a clean bulk gap, making the model a natural testbed for higher-order topology in quasicrystals.

The fourth row of Fig.~\ref{fig:other_examples} shows a Haldane-type extension with next-nearest-neighbor (NNN) hopping \cite{haldane1998qhe}. Increasing $\lambda$ mimics lattice shaking \cite{Beugeling2012nnn}, enhancing indirect hopping in driven-lattice and moiré settings. The third column shows the Penrose spectrum in a perpendicular magnetic field as $\lambda$ increases: additional hopping channels reshape quasiperiodic interference, closing some gaps, opening others, and broadening the spectrum. The combined tuning of magnetic flux and NNN hopping therefore drives spectral transitions and provides a route to engineering bandwidth, gap hierarchies, and localization-relevant spectral structure in quasicrystals.

The final row treats spinless particles on a square lattice in a perpendicular nonuniform field
$
B_z(\mathbf r)=C_1+\frac{4C_2}{\pi}e^{-(x^2+y^2)} .
$
In a Landau-gauge choice, only vertical hops $(x_1,y_1)\to(x_1,y_2)$ acquire the Peierls phase
$$\setlength\abovedisplayskip{5pt}\setlength\belowdisplayskip{5pt}
\theta_{1,2}
=
C_1x_1(y_2-y_1)
+
C_2\bigl[\operatorname{erf}(x_1)+1\bigr]
\bigl[\operatorname{erf}(y_2)-\operatorname{erf}(y_1)\bigr],
$$
where $\operatorname{erf}$ is the error function. The model describes a Gaussian magnetic texture superposed on a uniform field, as in micromagnet-patterned two-dimensional materials, and is related to nonuniform-field settings in electron gases, graphene, and cold-atom optical lattices \cite{Ye1995nonuniform,Carmona1995nonuniform,Roy2012nonuniform,Park2008nonuniform,DellAnna2011nonuniform,Aidelsburger2011nonuniform,Struck2013nonuniform,Creffield2016nonuniform}. We fix $C_2=25$ and vary $C_1$. The bulk spectrum remains close to the uniform-field Hofstadter spectrum, while the Gaussian perturbation creates levels that split off into spectral gaps.

\clearpage
\widetext

\begin{center}
\textbf{\large Supplemental Materials to\\``Contamination-free resolution of Cantor spectra and magic-angle localization\\in moiré quasicrystals and aperiodic media''\\\normalsize\vspace{4mm} James Chok, Matthew J. Colbrook, Mark Embree, Jake Fillman}
\end{center}

\setcounter{equation}{0}
\setcounter{figure}{0}
\setcounter{table}{0}
\setcounter{page}{1}
\makeatletter
\renewcommand{\theequation}{S\arabic{equation}}
\renewcommand{\thefigure}{S\arabic{figure}}
\renewcommand{\bibnumfmt}[1]{[S#1]}

\vspace{5mm}

\section{Computing Covers}

We describe methods for constructing covers of $\Sp(H)$ for bounded self-adjoint operators $H$. Section~\ref{sec:method_covers} treats the setting in which sets $\Gamma_n(H)$ satisfy
$
\Sp(H)\subseteq \Gamma_n(H)$ and 
$\Gamma_n(H)\to \Sp(H)$ as $n\to\infty$.
Thus $\Gamma_n(H)$ provides an increasingly accurate spectral enclosure. Although this assumption is strong, Section~\ref{sec:method_comp_spec} gives a constructive procedure for general bounded self-adjoint operators with finite dispersion. In the chosen basis, this means that there is a function $f:\mathbb N\to\mathbb N$, with $f(n)\geq n+1$, such that
$
\langle j|H|k\rangle=0$ for all $1\leq k\leq n$ and $j>f(n)$.
Equivalently, the first $n$ columns of $H$ have support only in the first $f(n)$ rows, generalizing the notion of a banded matrix.

\subsection{Covers of One-Dimensional Quasicrystals}\label{sec:method_covers}
Classic examples of one-dimensional quasicrystals are the Fibonacci \cite{Sut87, Damanik_Gorodetski_Yessen_2016_fib, Jagannathan_2021_fib, Damanik_Embree_Gorodetski_Tcheremchantsev_2008_fib}, Thue--Morse \cite{Bel90, Cheng_Savit_Merlin_1988, Kolar_Ali_Nori_1991}, and period-doubling \cite{BBG91} tilings. These models are governed by inflation rules that generate a one-sided sequence, given by
\begin{align*}
    \subst_{\textrm{FB}}&: 0\mapsto 01, 1\mapsto 0,\\
    \subst_{\textrm{PD}}&: 0\mapsto 11, 1\mapsto 10,\\
    \subst_{\textrm{TM}}&: 0\mapsto 01,1\mapsto 10.
\end{align*}
The Fibonacci and Thue--Morse sequences start with seed $0$; for period-doubling, the two initial seeds $0$ and $1$ are used separately. The one-sided sequence $\{\overline{\omega}_n\}_{n\in\mathbb{N}}$ is extended to a two-sided sequence that has the same local structure; see Chapter 10 of \cite{Damanik2025} for further details.

For the Fibonacci, period-doubling, and Thue--Morse sequences, sets $\Gamma_n(H)$ can be generated to cover the spectrum of the corresponding 1D Hamiltonian $H_{\lambda,\omega}$. Furthermore, these covers converge at a known rate. That is, $\Sp(H_{\lambda,\omega})\subset \Gamma_{n+1}(H)\subseteq\Gamma_{n}(H)$ with $\max_{x\in \Gamma_n(H)}\dist(x,\Sp(H_{\lambda,\omega}))\leq\varepsilon_n$ for a known sequence $\{\varepsilon_n\}$ that decreases monotonically to zero \cite{Colbrook_Embree_Fillman_2024}. 

For a given substitution rule, we generate $\Gamma_n(H)$ by combining the spectra of periodic approximations, which can be characterized by Bloch--Floquet theory. Let $\widetilde{\omega}^a=\{\omega^a_i\}_{i=0}^{K-1}$ be the sequence generated after $n$ substitutions with initial seed $a$. Here $K=K_n^a$ is the word length, and $n$ is taken sufficiently large that $K\geq3$. We construct the $K\times K$ Jacobi matrix 
$$
    J_{\pm}^a\ =\ \begin{pmatrix}
        \lambda \omega_0^a & 1 & & & \pm 1\\
        1 & \lambda \omega_1^a& \ddots & &\\
        & \ddots & \ddots & \ddots &\\
        & & \ddots & \lambda \omega_{K-2}^a & 1 \\
        \pm 1 & & & 1& \lambda \omega_{K-1}^a
    \end{pmatrix},
$$
where all unspecified entries are zero, and we drop the dependence on the coupling strength $\lambda$ and suppress the substitution depth $n$ in $J_\pm^a$ and their eigenvalues in the notation for brevity. Order the $2K$ eigenvalues (with multiplicity) of $J^a_{+}$ and $J^a_{-}$ as
$$
    A_1^a<A_2^a\leq A_3^a<A_4^a\leq\cdots\leq A_{2K-1}^a<A_{2K}^a,
$$
where strict inequalities separate the eigenvalues of $J_{\pm}^a$, and define
$$
    S^a_{n}\ =\ \bigcup_{j=1}^{K_n^a}\ [A_{2j-1}^a,A_{2j}^a].
$$
Then for any $\lambda > 0$, $\Sp(H_{\lambda, \omega})$ is covered by $\Gamma_n$, formed from unions of $S_{n}^a$. For the Fibonacci, period-doubling, and Thue--Morse Hamiltonians, $\Gamma_n$ is defined as $S_{n}^0\cup S^0_{n+1}$, $S^1_{n}\cup S^0_{n}$ and $S^0_{n}\cup S^0_{n+1}$, respectively \cite{Sut87, Colbrook_Embree_Fillman_2024, Puelz2015}. Furthermore, $\Gamma_n$ is decreasing in $n$ and converges to $\Sp(H_{\lambda,\omega})$. For the last part of the assumption, note that each band contained in $S^a_n$ (that comprises $\Gamma_n$) intersects $\Sp(H_{\lambda, \omega})$, and the width of each band converges to zero. Thus, setting $\varepsilon_n$ as the maximum length of the bands contained in the set comprising $\Gamma_n$ gives the required sequence. See \cite{Colbrook_Embree_Fillman_2024} for details.

\subsection{Operators with Finite Dispersion}
Operators with finite dispersion are defined via a function 
\( f:\mathbb{N}\to\mathbb{N} \) satisfying \( f(n) \geq n+1 \) and the condition \(\langle j|H|k\rangle = 0\) for all \(1\leq k\leq n\) and \(j>f(n)\). For Hamiltonians arising from nearest-neighbor hopping on a lattice, it is computationally useful to arrange the basis states \(|j\rangle\) according to the spatial position of the corresponding lattice sites. Given a column truncation of size \(n\), the lattice (and hence the Hamiltonian) must be expanded sufficiently to include all interactions involving those \(n\) sites. In this setting, \(f(n)\) is naturally defined as the index of the last nonzero row in the column-truncated matrix (note that this is not necessarily the last nonzero row of the $n$th column).

\begin{figure}
    \centering
    \includegraphics[width=0.4\linewidth]{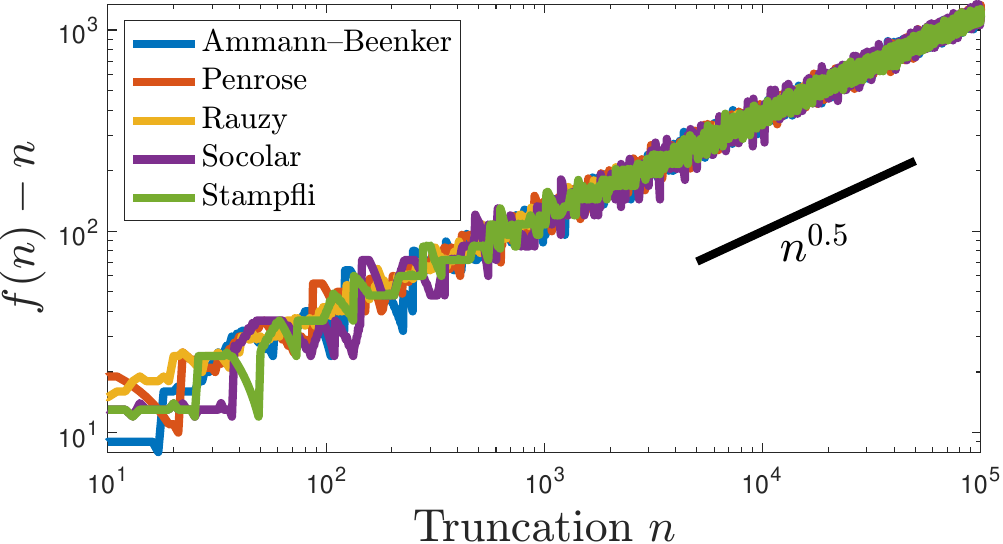}
    \captionsetup{justification=justified, singlelinecheck=false, width=\linewidth}
    \caption{\justifying Finite dispersion function $f(n)$ for hopping Hamiltonians on several 2D quasiperiodic tilings. The vertical axis shows the excess growth $f(n)-n$ as a function of $n$, with fitted scaling behavior indicated. For comparison, the bilateral 1D case gives $f(n)-n=O(1)$ under site-count indexing.}
    \label{fig:finite_dispersion}
\end{figure}

For the hopping Hamiltonian on a 2D lattice
\begin{eqnarray}\label{eq:magnetic_hamiltonian}
    H_{\mathbf B}
=
-\sum_{\langle j,k\rangle}
\left(
e^{i\theta_{j,k}}|j\rangle\langle k|
+
e^{-i\theta_{j,k}}|k\rangle\langle j|
\right),
\qquad \theta_{k,j}=-\theta_{j,k},
\end{eqnarray}
the associated finite dispersion function $f$ can be seen in Fig.~\ref{fig:finite_dispersion} for various 2D quasiperiodic tilings. Across all cases, we observe that the excess growth $f(n)-n$ scales sublinearly as $\sim n^{0.5}$, reflecting the growth of the boundary halo needed to capture local interactions under the chosen enumeration of a 2D quasiperiodic tiling. This behavior contrasts sharply with one-dimensional models, such as
$$
    H_{\alpha, \omega} = \sum_{j\in\mathbb{Z}}\left(|j\rangle\langle j-1| + \alpha \omega_j|j\rangle\langle j| + |j\rangle\langle j + 1|\right),
$$
where, for the alternating enumeration $0,1,-1,2,-2,\ldots$, the dispersion function can be chosen as $f(n)=n+2$: the first $n+2$ sites contain the interval of $n$ sites and its two exterior neighbors. Thus, the interaction halo has bounded size in 1D, whereas its size grows with the boundary in 2D.

\subsection{Covers of General Bounded Self-Adjoint Hamiltonians with Finite Dispersion}\label{sec:method_comp_spec}
For a bounded self-adjoint Hamiltonian \(H\) with finite dispersion function \(f(n)\), spectral covers can be constructed using the singular values of rectangular truncations of \(H\). Let $\sigma_{\inf}(\cdot)\geq 0$ denote the smallest singular value and $P_m$ denote the orthogonal projection onto the first $m$ sites. For \(z \in \mathbb{C}\), define $\Phi_{n}(z,H)=\sigma_{\inf}(P_{f(n)}(H-zI)P_{n}^*)$, and
$$
    \widehat{\Phi}_{n}(\delta; z, H)\ =\ \delta \lfloor\Phi_{n}(z, H)/ \delta\rfloor,
$$
which rounds $\Phi_{n}(z,H)$ down to the nearest integer multiple of $\delta$. Evaluating $\widehat{\Phi}_{n}(\delta; z, H)$ on a $\delta$-mesh grid over $z\in[-n,n]$,
$$
    G_{\delta,n}\ =\ \{j\cdot \delta : j\in\mathbb{Z},\, |j\cdot\delta|\leq n\},
$$
we approximate the spectrum as
\begin{equation}\label{eq:spectrum_approximation}
    \widetilde{\Gamma}_{\delta, n}(H) = [-n, n]\ \bigg{\backslash} \ \bigcup_{w\in G_{\delta, n}}D\big(w, \widehat{\Phi}_{n}(\delta;w, H)\big),
\end{equation}
where $D(x, r)$ is an open ball of radius $r$ centered at $x$. We write $\overline{D}(x,r)$ for the corresponding closed ball. Notice that our approximation in this case has an extra parameter $\delta$, reflecting the difficulty of estimating the spectrum for a general operator.

Since $H$ is bounded, the monotonic convergence of $\Phi_{n}(z,H)\to\dist(z,\Sp(H))$ as $n\to\infty$ implies that $\widehat{\Phi}_n(\delta;z,H)$, and by extension $\widetilde{\Gamma}_{\delta, n}(H)$, is eventually constant for large enough $n$ and fixed $\delta >0$. Concretely, this occurs when $|\Phi_{n}(z,H) - \dist(z,\Sp(H))|<\delta$, which implies that $\widehat{\Phi}_n(\delta; z,H)\leq\dist(z,\Sp(H))$. Thus, for large enough $n$ relative to $\delta$, $\Sp(H)\subseteq \widetilde{\Gamma}_{\delta, n}(H)$, and $\dist_{z\in\widetilde{\Gamma}_{\delta, n}}(z,\Sp(H))\leq \delta$. Taking the limit as $n\to\infty$, $\widetilde{\Gamma}_{\delta,n}(H)\to\widetilde{\Gamma}_{\delta}(H)$, we have that 
$$
    \Sp(H)\subset\widetilde{\Gamma}_{\delta}(H)\subset\Sp(H)+\overline{D}(0, 2\delta)
$$
and, for $\eta<\delta$, $\widetilde{\Gamma}_{\eta}(H)\subseteq \widetilde{\Gamma}_{\delta}(H)$.

In practice, it is difficult to calibrate the relative size of $n$ and $\delta$ to ensure $\widetilde{\Gamma}_{\delta,n}(H)$ covers $\Sp(H)$. However, by construction of the algorithm, we have error bounds of the form 
$$
    \sup_{z\in\widetilde{\Gamma}_{\delta,n}(H)}\ \dist(z, \Sp(H))\ \leq\ E_{\delta, n}(H),
$$
where
\begin{equation}\label{eq:spectrum_resolution}
    E_{\delta, n}(H) = \max_{z\in \widetilde{\Gamma}_{\delta, n}(H) \cap G_{\delta, n}}\Phi_{n}(z,H).
\end{equation}
A desired spectral resolution of $\delta$ can then be obtained by increasing $n$ until $E_{\delta, n}(H)=\delta$. While this condition does not tell us if $\widetilde{\Gamma}_{\delta,n}(H)$ is a cover of $\Sp(H)$, we do have that $\widetilde{\Gamma}_{\delta,n}(H)\subset \Sp(H)+\overline{D}(0,E_{\delta,n}(H))$. Thus, this error bound allows us to compute the spectrum without spectral pollution. 

\section{Provably Convergent Algorithm for Spectral Properties}
The Solvability Complexity Index (SCI) hierarchy provides a rigorous framework for classifying the computational difficulty of mathematical problems, especially in infinite-dimensional settings. It measures the number of nested limiting processes an algorithm requires to approximate a desired quantity. Some problems can be solved with a single limit, such as refining discretizations, while others require towers of successive limits, reflecting deeper layers of computational complexity. This structure yields a natural hierarchy of problems solvable with at most $k$ limiting operations; for many canonical examples, this value of $k$ is sharp. The classification can also be refined according to whether convergence occurs from below or above. In this way, the SCI hierarchy organizes computational problems by their intrinsic complexity and provides a universal language for comparing seemingly different tasks on a common scale.

The SCI hierarchy is particularly powerful in spectral theory, where infinite-dimensional operators often have spectra that resist direct computation. It classifies spectral quantities, such as measure, dimension, and connectivity, according to both computability and the number of limiting procedures required. For example, computing the spectrum of a general bounded operator on a separable Hilbert space requires three successive limits for convergence in the Hausdorff metric \cite{Hansen_JAMS}, and this depth is sharp \cite{ben2020can,colbrook2022computation}. Although classical methods typically use a single refinement step, such as increasing the truncation size of the Hamiltonian, multiple limits are sometimes unavoidable and reveal the intrinsic complexity of spectral computation. Conversely, for suitable operator classes, one can construct single-limit algorithms with rigorous error control \cite{colbrook2022foundations,Colbrook_Embree_Fillman_2024}. Thus, the SCI hierarchy identifies fundamental barriers to computation while guiding the design of optimal algorithms that attain them.

\subsection{Brief Primer on the SCI Hierarchy}
A problem is described by a quadruple $\{\Xi,\Omega,\mathcal{M},\Lambda\}$: the \textit{quantity of interest} $\Xi$ (e.g., the spectrum or its measure), the \textit{class of inputs} $\Omega$ (e.g., operators on a Hilbert space), the \textit{metric space} $\mathcal{M}$ in which approximation is measured, and the \textit{evaluation set} $\Lambda$ describing the information accessible to algorithms. An algorithm $\Gamma$ can only use finite data from $\Lambda$, and its consistency ensures that indistinguishable inputs lead to the same output.

\begin{figure}
    \centering
    \includegraphics[width=0.6\linewidth]{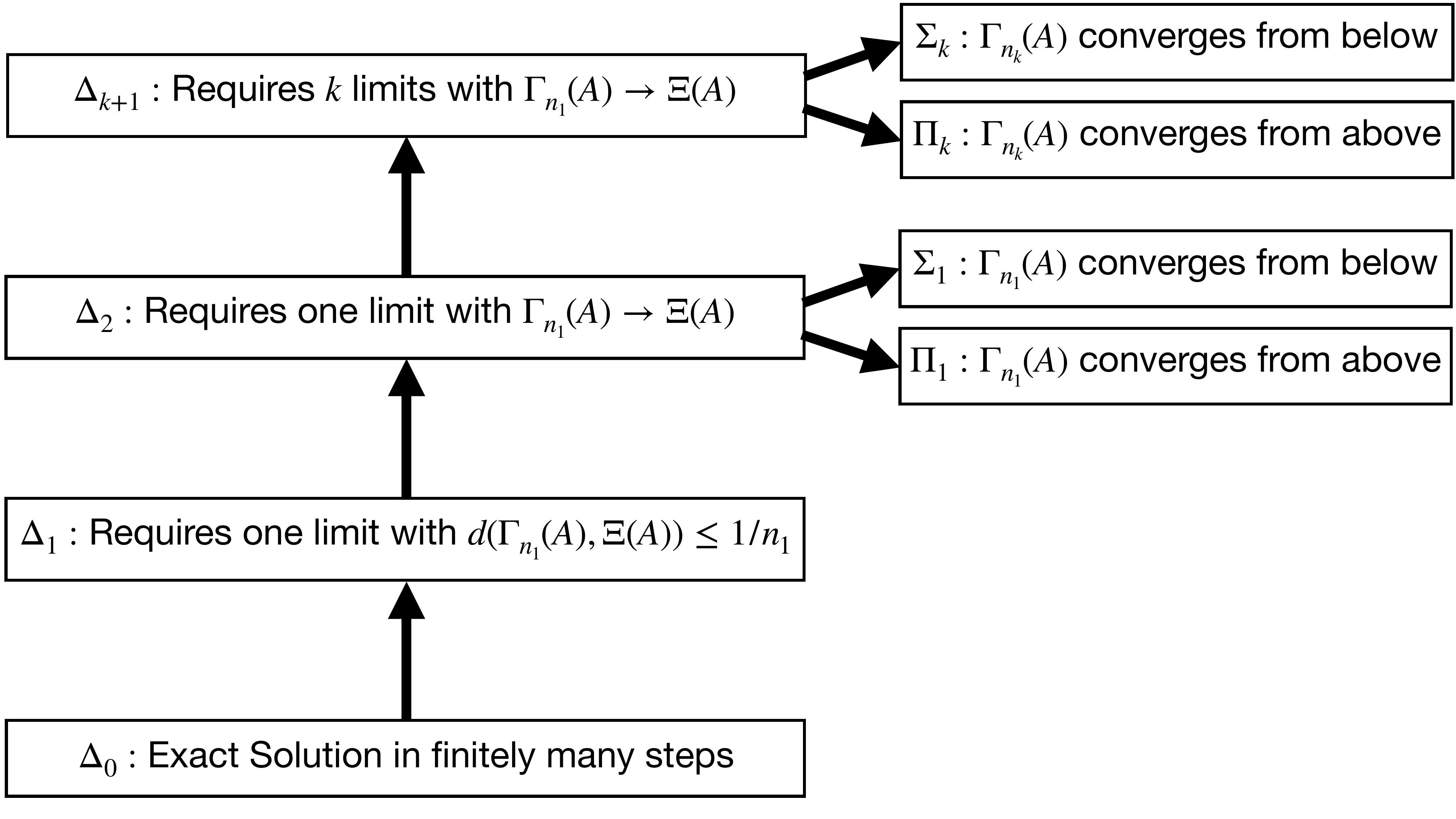}
    \captionsetup{justification=justified, singlelinecheck=false, width=\linewidth}
    \caption{\justifying Schematic of the Solvability Complexity Index (SCI) hierarchy. 
Problems in $\Delta_0$ can be solved exactly with finitely many operations, 
while $\Delta_1$ problems require a single limiting process with full error control. More generally, $\Delta_{k+1}$ problems can be computed using at most $k$ successive limits. 
The refinements $\Sigma_k$ and $\Pi_k$ describe monotone convergence from 
below or above, respectively.}
    \label{fig:SCI}
\end{figure}

Problems solvable in finitely many operations lie in $\Delta_0$ (e.g., inversions of non-singular $n\times n$ matrices). Those computable with a single convergent sequence of algorithms (with error control) belong to $\Delta_1$. More generally, for any $A\in\Omega$, the tower is constructed as follows (from \cite{Colbrook_Embree_Fillman_2024}).
\begin{center}
\begin{tabular}{rrl}
level~1: & $\Gamma_{n_k, \ldots, n_2, n_1}(A)$ \!\!\!\!\!\!& \\[7pt]
level~2: & $\Gamma_{n_k, \ldots, n_2}(A)$ \!\!\!\!&\!\! $\displaystyle{} =\ \lim_{n_1\to\infty} \Gamma_{n_k,\ldots, n_2, n_1}(A)$ \\[7pt]
$\vdots$\ \ \ \ \ \  &  & $\ \,\vdots$ \\[7pt]
level~$k$: & $\Gamma_{n_k}(A)$\!\!\!\!& $\displaystyle{}\ =\ \lim_{n_{k-1}\to\infty} \Gamma_{n_k,n_{k-1}}(A)$ \\[12pt]
solution:&  $\Xi(A)$\!\!\!\!& $\displaystyle{}\ =\ \lim_{n_k \to\infty} \Gamma_{n_k}(A)$
\end{tabular}
\end{center}
The SCI is the fewest number of limits needed to solve a computational problem. Problems requiring $k$ successive limits fall into $\Delta_{k+1}$. Additional refinements $\Sigma_k$ and $\Pi_k$ capture cases where convergence is monotone from below or above in the final limit. A diagrammatic representation of this hierarchy is shown in Figure~\ref{fig:SCI}. In this way, the SCI hierarchy both measures the intrinsic complexity of a problem and identifies opportunities in which restricting the input to problems with additional structure lowers the SCI, enabling more efficient algorithms. 

\subsection{Covers of the Spectrum}
Section \ref{sec:method_covers} provided an algorithm that produces the sequence of sets $\Gamma_{n}(H)$ such that $\Gamma_{n}(H)\to\Sp(H)$ with full error control, thus producing a $\Delta_1$ algorithm for $\Sp$. For the general case described in Section \ref{sec:method_comp_spec}, the algorithm $\widetilde{\Gamma}_{1/n_2,n_1}(H)$ (Eq.~\eqref{eq:spectrum_approximation}) can be described by the SCI hierarchy as $\Gamma_{n_2,n_1}(H)=\widetilde{\Gamma}_{1/n_2,n_1}(H)$, and converges from above to $\Sp(H)$ under two limits, making it a $\Delta_3$ and $\Pi_2$ algorithm. 

In both cases, the algorithm produces a decreasing sequence of approximations
\begin{eqnarray}\label{eq:random_random_1}
    \Gamma_n(H)\ =\ \bigcup_{m=1}^{M_n(H)}[a_{m,n}(H),\, b_{m, n}(H)]
\end{eqnarray}
Here the intervals are the pairwise disjoint connected components, obtained by merging overlapping or touching intervals. These sets satisfy $\Gamma_n(H)\to\Sp(H)$. In the case of two limits, \eqref{eq:random_random_1} is understood as $\Gamma_{n_2}(H)=\lim_{n_1\to\infty}{\Gamma}_{n_2,n_1}(H)$. Furthermore, let $\varepsilon_n = d_H(\Gamma_n(H), \Sp(H))$, where $d_H$ denotes Hausdorff distance. Then $\{\varepsilon_n\}$ is a decreasing sequence that converges to zero. We distinguish this true error from a computable upper bound $E_n\geq\varepsilon_n$ tending to zero. This control over the approximation allows us to compute spectral properties accurately.

\subsection{Box-Counting Dimension}
In this section, we assume that the lower and upper box-counting dimensions of $\Sp(H)$ are equal (equivalent to restricting the class of inputs $\Omega$ in the SCI hierarchy to operators with this property). Define the box-counting dimension of a nonempty bounded set $F\subseteq\mathbb{R}$, when the limit exists, as 
$$
    {\dim}_B(F)\ =\ \underset{k\to\infty}{\lim}C_{\delta_k}(F),
$$
for $C_{\delta}(F)=\frac{\log N_{\delta}(F)}{\log(1/\delta)}$ with $0<\delta<1$, where $N_{\delta}(F)$ is the number of $\delta$-mesh intervals (i.e., $[\delta i, \delta (i+1)]$ for $i\in\mathbb{Z}$) that intersect $F$. The sequence $\{\delta_k\}$ should be strictly decreasing with $\delta_k\to0$. 

For a given $0<\delta<1$, the covers $\Gamma_n$ allow us to compute $N_{\delta}(\Sp(H))$ within a factor of three as follows. First, since $\Sp(H)\subset \Gamma_n(H)$, we must have
$$
    N_{\delta}(\Sp(H))\ \leq\ N_{\delta}(\Gamma_n),\quad\forall n\in \mathbb{N}.
$$
Since the covers $\Gamma_n$ have an associated error bound $E_n$ that decreases to zero, let $n(\delta)$ be the smallest positive integer such that $E_m\leq \delta$ for all $m\geq n(\delta)$. Since $\Gamma_{n(\delta)}\subset \Sp(H)+\overline{D}(0,\delta)$, any $\delta$-mesh covering of $\Sp(H)$ can be extended to cover $\Gamma_{n(\delta)}$ by extending each $\delta$ interval to the left and right by $\delta$, yielding an interval of length $3\delta$. Thus, 
$$
    N_{\delta}(\Sp(H))\ \leq\ N_{\delta}(\Gamma_{n(\delta)})\ \leq\ 3N_{\delta}(\Sp(H)).
$$
Thus, 
$$
    C_{\delta_k}(\Sp(H)) \leq C_{\delta_k}(\Gamma_{n(\delta_k)}) \leq c_k + C_{\delta_k}(\Sp(H)),
$$
where $c_k=\log(3)/\log(1/\delta_k)$. Since $c_k\to0$ as $k\to\infty$, the sequence converges to $\dim_B(\Sp(H))$ from above, making this a $\Pi_1$ algorithm. 

In the two-limit construction, $\Gamma_{n_2}=\lim_{n_1\to\infty}\Gamma_{n_2,n_1}$, the same reasoning applies. In this case, the box-counting dimension becomes a $\Pi_2$ algorithm.

\subsection{Lebesgue Measure and Number of Spectral Gaps}
Let $U\subset \mathbb{R}$ be measurable, and denote the Lebesgue measure of $U$ by $|U|$. Since $\Gamma_n(H)$ is a $\Pi_1$ algorithm that converges to $\Sp(H)$, it directly gives a method to compute $|\Sp(H)|$ in one limit. In particular,
$$
    |\Gamma_n(H)|\ =\ \sum_{m=1}^{M_n(H)} \left(b_{m,n}(H) - a_{m, n}(H)\right)
$$
can be computed in finitely many arithmetic operations. Clearly, $|\Gamma_n(H)|$ converges to $|\Sp(H)|$ from above, giving a $\Pi_1$ algorithm.

The covers $\Gamma_n(H)$ also provide information about the number of bounded spectral gaps. For nested covers whose every connected component intersects $\Sp(H)$, the number $M_n(H)-1$ of bounded intervening gaps converges from below to the number of bounded spectral gaps, yielding a $\Sigma_1$ algorithm. 

In the two-limit construction, $\Gamma_{n_2}(H)=\lim_{n_1\to\infty}\Gamma_{n_2,n_1}(H)$, the same reasoning applies, and computing the Lebesgue measure becomes a $\Pi_2$ algorithm, while computing the number of bounded spectral gaps under the same component-intersection assumption becomes a $\Sigma_2$ algorithm (see \cite{Colbrook_Embree_Fillman_2024} for details). 

\begin{figure}
    \centering
    \includegraphics[width=0.48\linewidth]{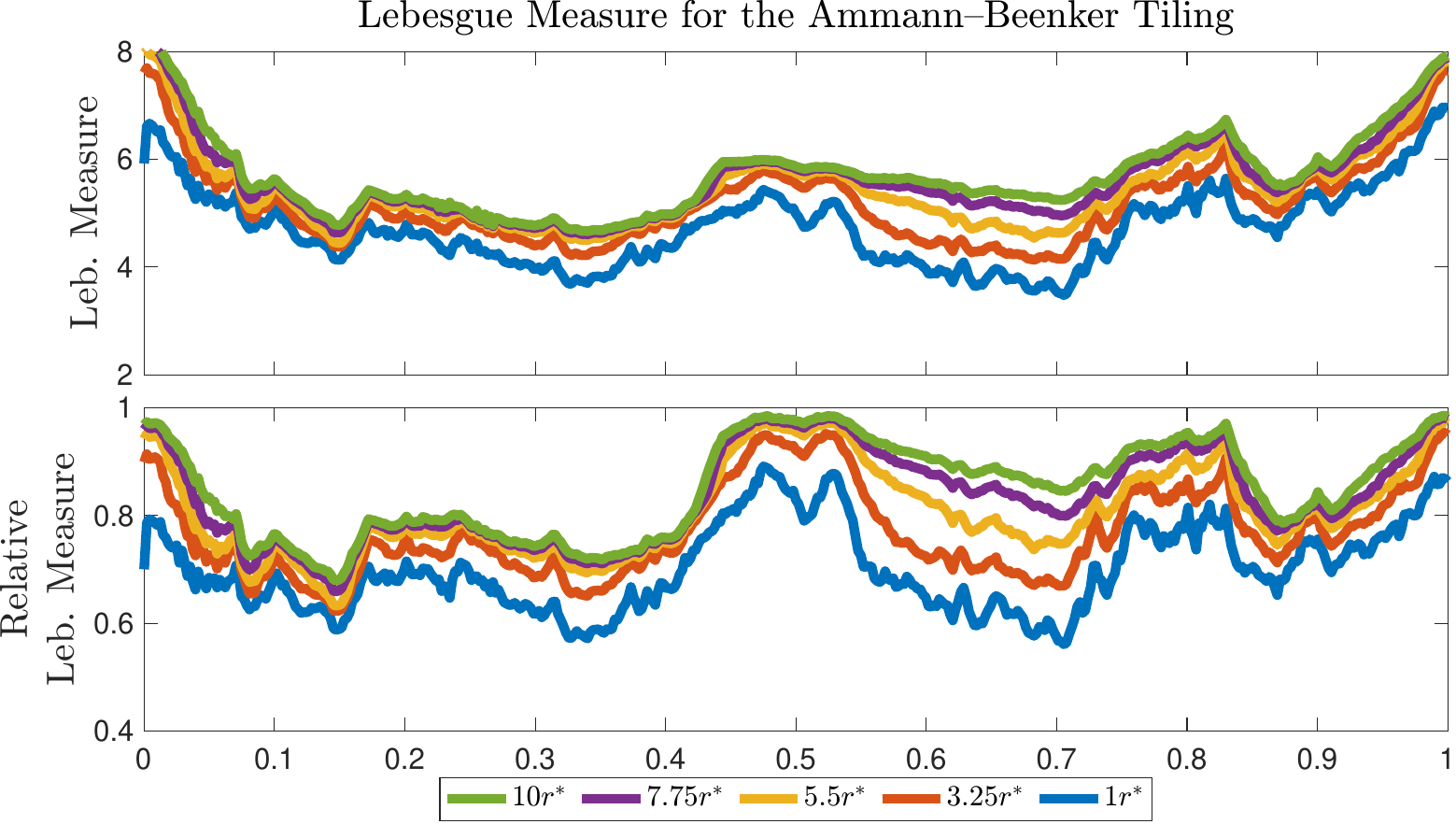}
    \includegraphics[width=0.48\linewidth]{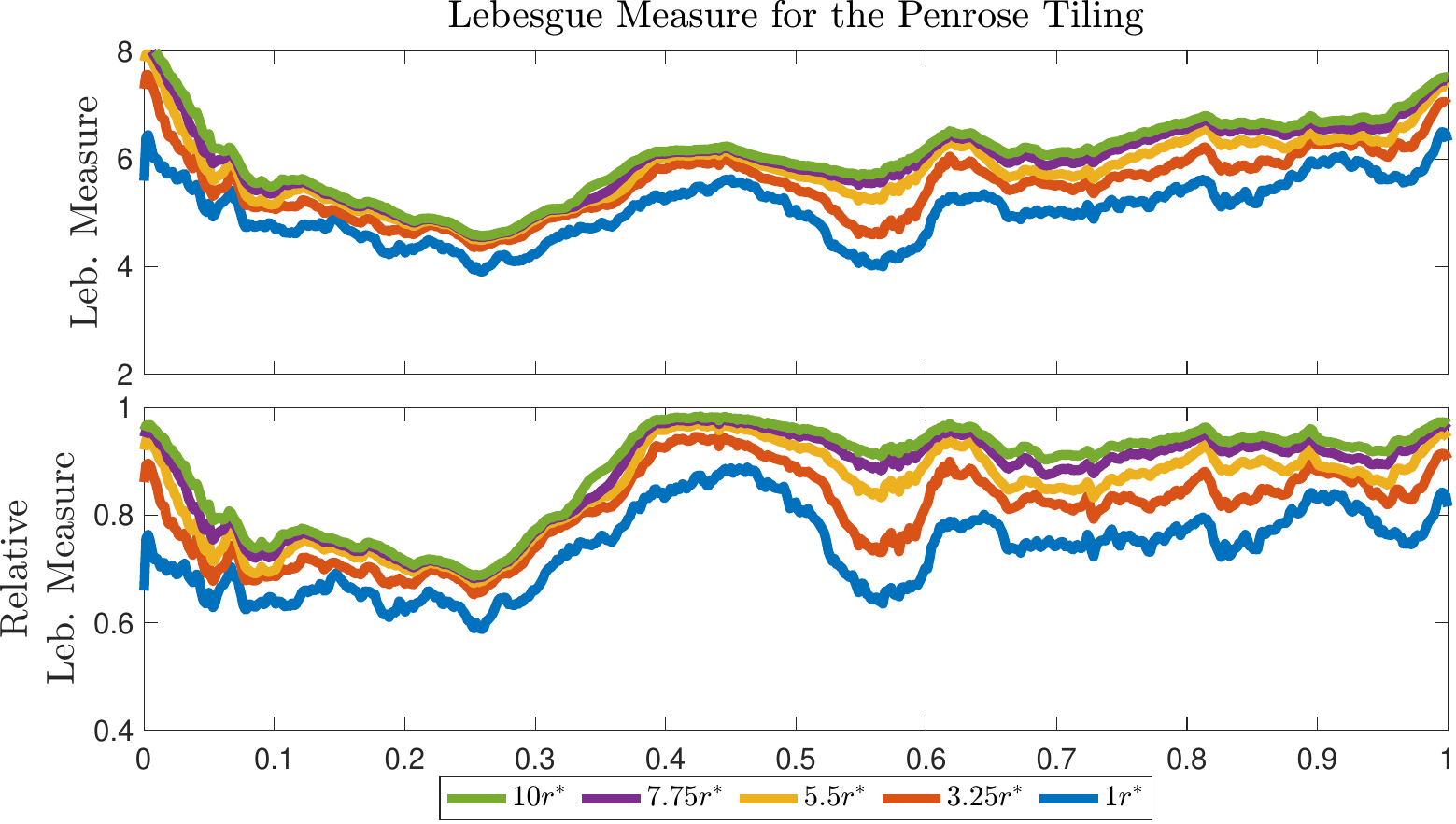}\\\vspace{5mm}
    \includegraphics[width=0.48\linewidth]{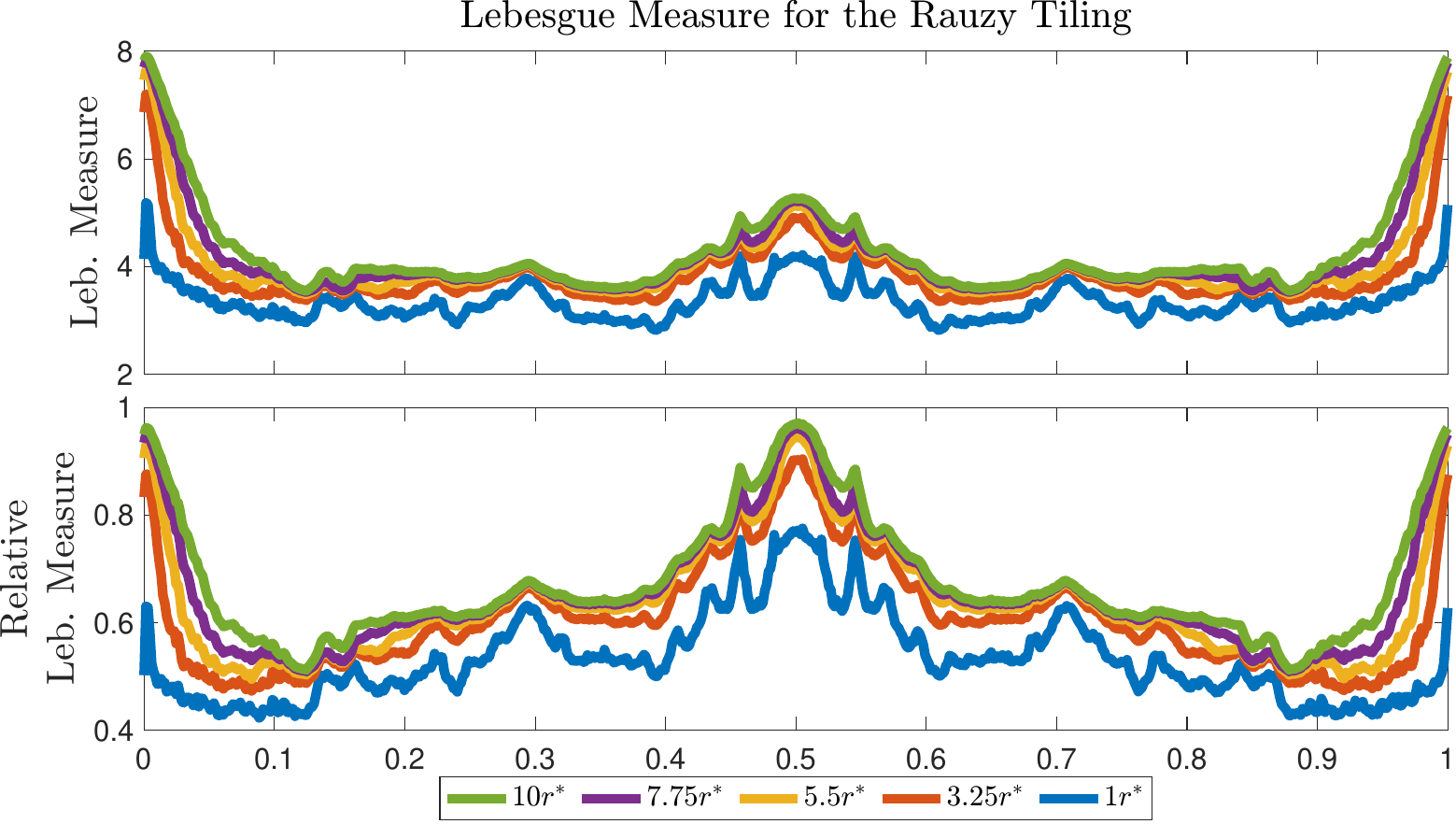}
    \includegraphics[width=0.48\linewidth]{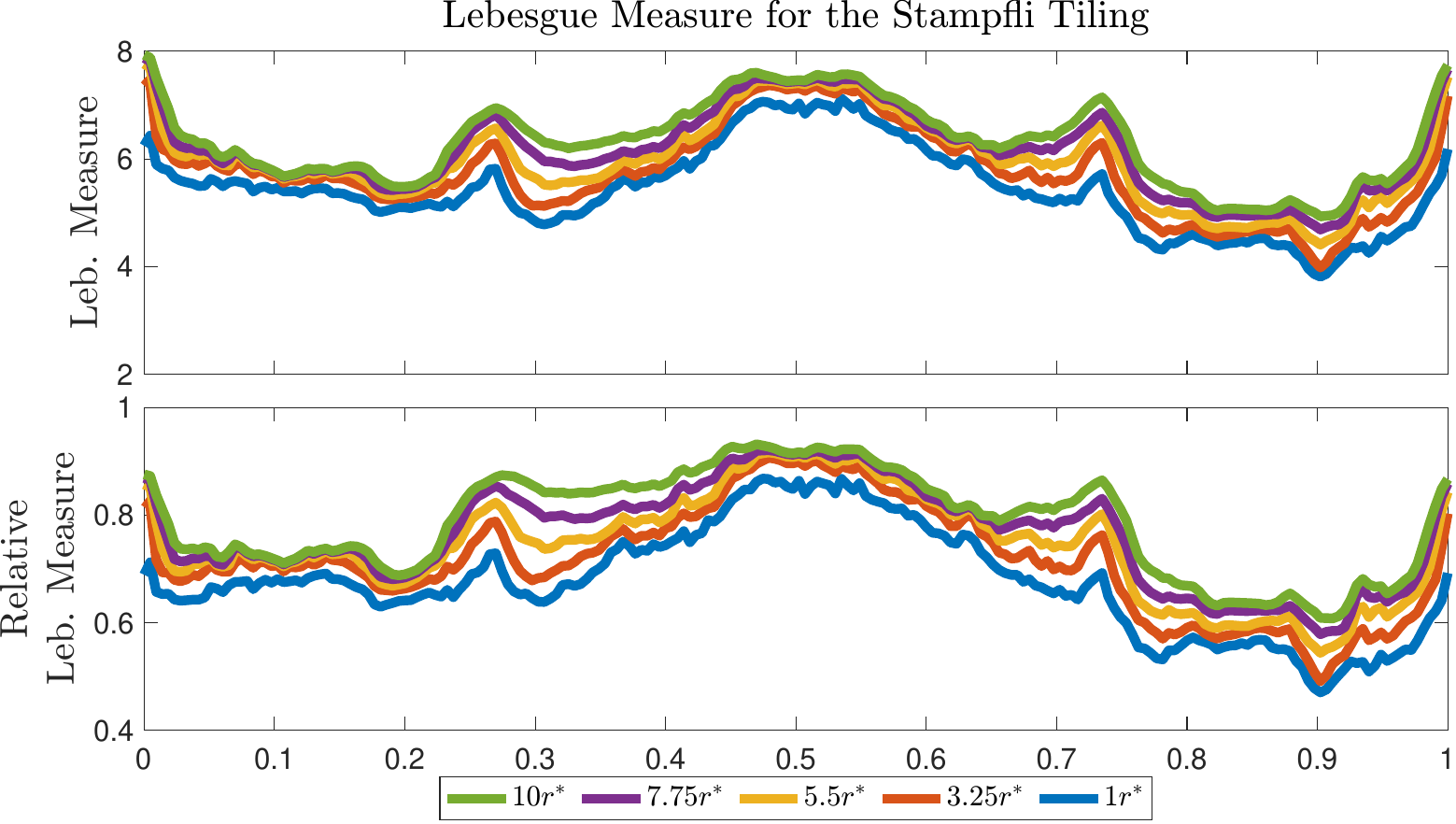}\\
    \captionsetup{justification=justified, singlelinecheck=false, width=\linewidth}
    \caption{\justifying Lebesgue measure of the spectrum for the Ammann--Beenker, Penrose, Rauzy, and Stampfli tilings under varying magnetic field strengths (horizontal axis). Top panels: raw Lebesgue measure as a function of flux. Bottom panels: Lebesgue measure normalized by the width of the convex hull of the spectrum. Different curves correspond to decreasing mesh resolutions $\delta$, with finer resolutions systematically reducing the measure by resolving additional gaps in the spectrum.}
    \label{fig:supp_lebesgue}
\end{figure}

In practice, we approximate the Lebesgue measure using $\delta\cdot N_{\delta}(\Sp(H))$, for decreasing $\delta$-resolutions, until $\delta=r^*=E_{\delta,n}(H)$ (defined in \eqref{eq:spectrum_resolution}), the resolution of the approximated spectrum. The convergence of the algorithm to the Lebesgue measure of the spectrum of the infinite-dimensional Hamiltonian for several quasicrystals is shown in Fig.~\ref{fig:supp_lebesgue}. As in the main text, decreasing the mesh resolution $\delta$ systematically reduces the measure, reflecting the resolution of increasingly fine-scale gaps. Notably, however, certain magnetic field strengths consistently retain a larger measure across all resolutions. This behavior indicates denser spectra with more persistent bands, suggesting higher fractal dimension and enhanced transport capacity.

\section{Localized Eigenfunctions}
Compactly supported eigenfunctions of $H$ can be identified by working with small square truncations of the Hamiltonian. In these truncations, repeated eigenvalues often correspond to right eigenvectors whose sparsity patterns encode combinations of localized modes. Small truncations can make these sparsity patterns easier to identify. To isolate a single localized eigenfunction at energy $E$, we seek linear combinations within the degenerate eigenspace $\ker(P_nHP_n^*-EI)$ whose components cancel on lattice sites outside the region of interest. These combinations remain in the eigenspace while concentrating support on the desired region.

\begin{figure}[t]
         \centering
  \setlength{\fboxsep}{0pt}
  \fbox{
    \begin{minipage}[b]{0.4\textwidth}
      \centering
      \vspace{1pt}{Socolar}\par\vspace{0.1cm}
      \includegraphics[width=0.46\textwidth]{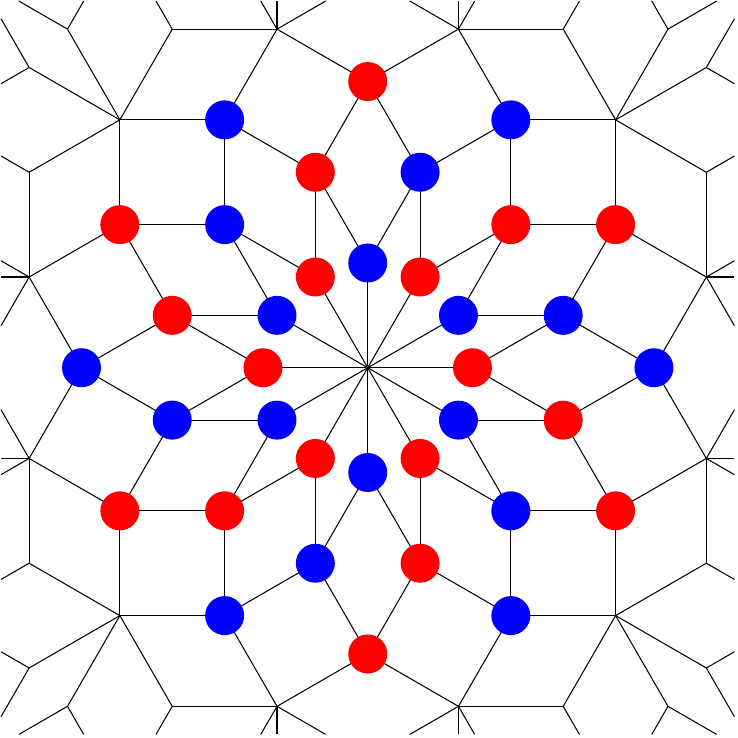}
      \includegraphics[width=0.46\textwidth]{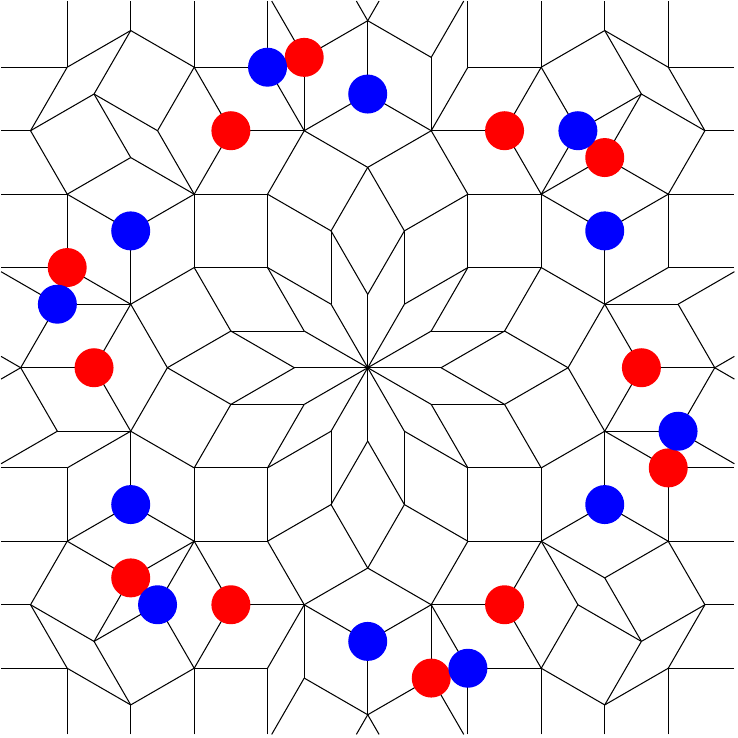}
    \end{minipage}
  }
  \hspace{0.0\textwidth}
  \fbox{
    \begin{minipage}[b]{0.4\textwidth}
      \centering
      \vspace{1pt}{Stampfli}\par\vspace{1pt}
      \includegraphics[width=0.46\textwidth]{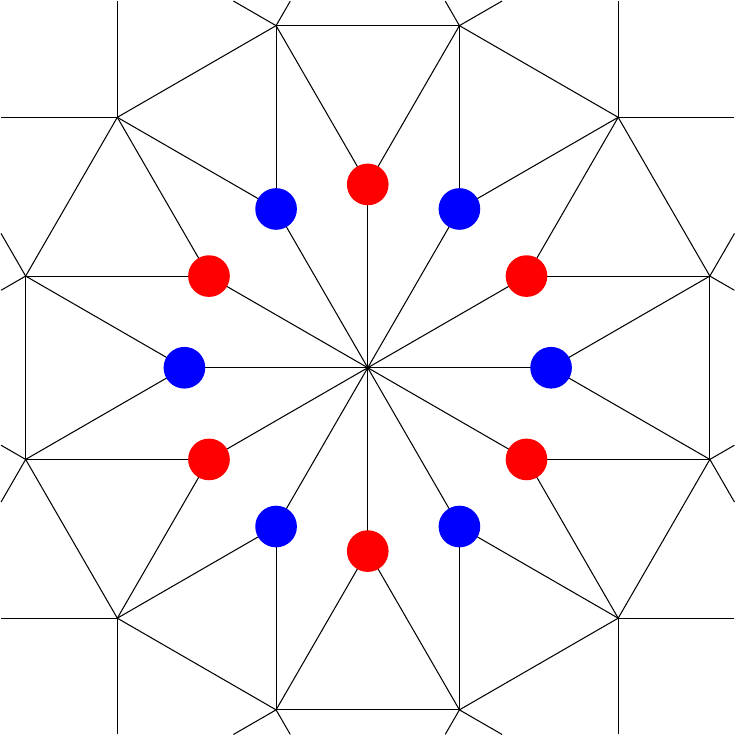}
      \includegraphics[width=0.46\textwidth]{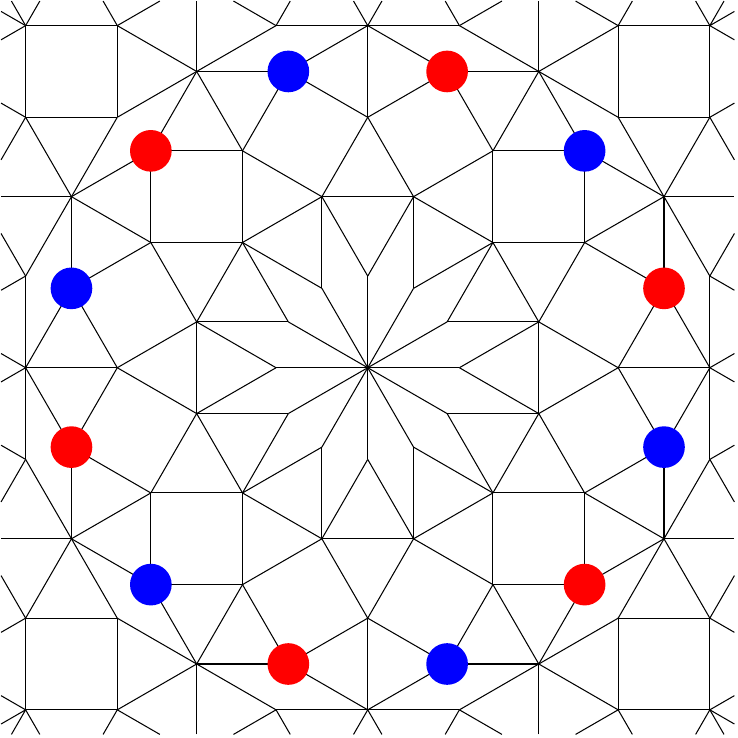}
    \end{minipage}
  }
\vspace{-2mm}
        \captionsetup{justification=justified,singlelinecheck=false, width=\linewidth}
        \caption{\justifying Spatially localized eigenstates for $E=0$ on the Socolar tiling (left) and Stampfli tiling (right). The highlighted sites (red implies  $\varphi_i=1$;  blue implies $\varphi_i=-1$) indicate the support of eigenfunctions confined to a small region of the tiling.}\vspace{-2mm}
        \label{fig:stampfli_socolar_local_eigen}
\end{figure}

\begin{figure}[t]
    \centering
    \fbox{
    \begin{minipage}[b]{0.4\textwidth}
      \vspace{1pt}{Socolar}\par\vspace{3pt}
      \begin{minipage}[b]{0.49\textwidth}
      $E=0$
      \includegraphics[width=0.9\textwidth]{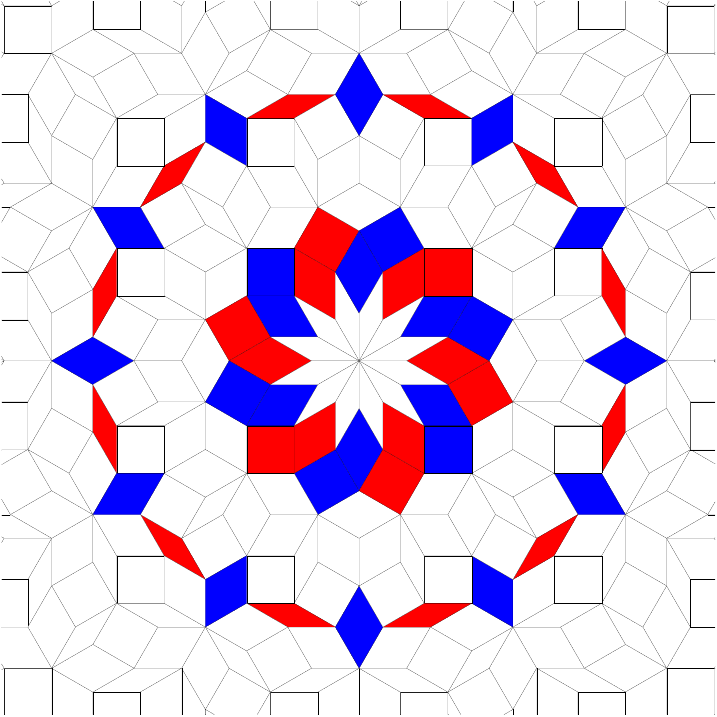}
      \end{minipage}
      \begin{minipage}[b]{0.49\textwidth}
      $E=2$
      \includegraphics[width=0.9\textwidth]{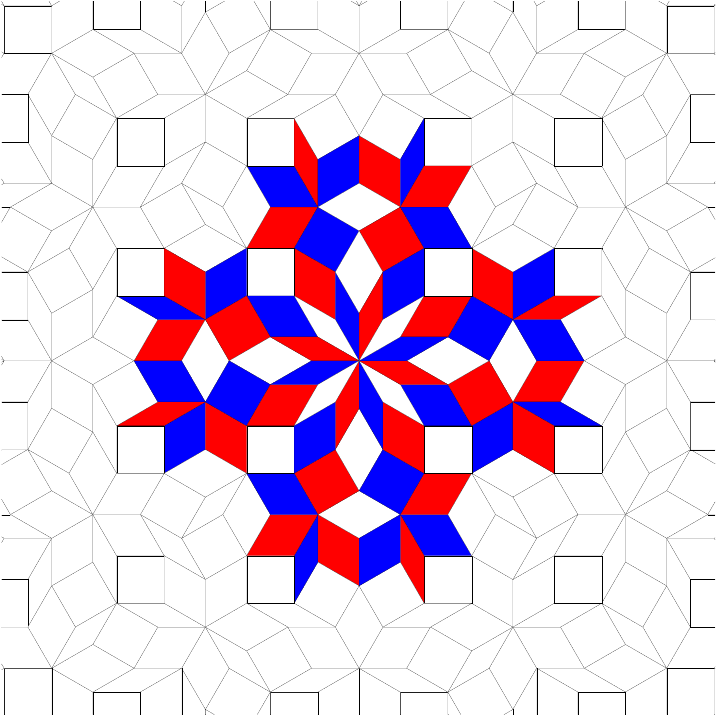}
      \end{minipage}
    \end{minipage}
    }
    \vspace{2mm}
    \fbox{
    \begin{minipage}[b]{0.4\textwidth}
      \vspace{1pt}{Stampfli}\par\vspace{1pt}
      \begin{minipage}[b]{0.49\textwidth}
      $E=-1$
      \includegraphics[width=0.895\textwidth]{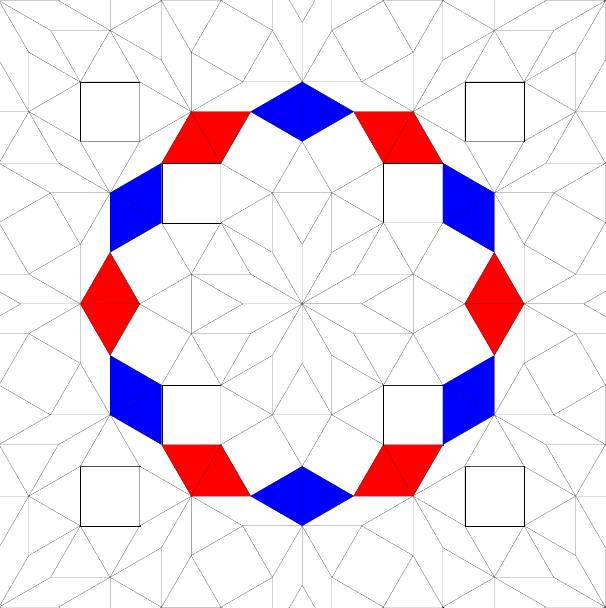}
      \end{minipage}
      \begin{minipage}[b]{0.49\textwidth}
      $E=2$
      \includegraphics[width=0.895\textwidth]{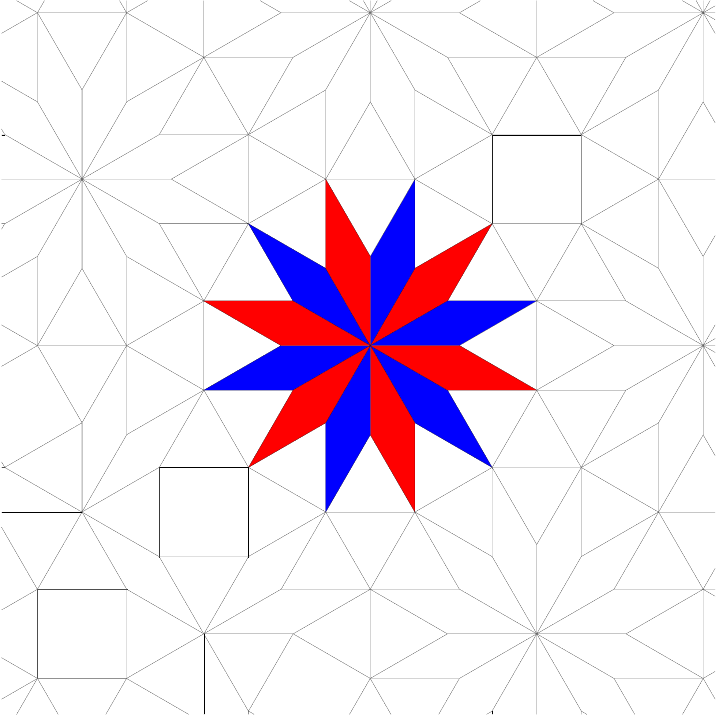}
      \end{minipage}
    \end{minipage}
    }
    \vspace{-2mm}
    \captionsetup{justification=justified,singlelinecheck=false, width=\linewidth}
    \caption{\justifying{Spatially localized eigenstates for the face lattice on the Socolar tiling (left) and Stampfli tiling (right). The highlighted sites (red implies $\varphi_i=1$; blue implies $\varphi_i=-1$) indicate the support of eigenfunctions confined to a small region of the tiling.}}\label{fig:stampfli_socolar_face_local_eigen}
\end{figure}

Finally, the candidate localized mode must be verified on a truncation large enough to contain its support and every vertex connected to it. On such a patch, the exact residual identity $P_{f(n)}(H-EI)P_n^*\psi=0$ is a complete test that the zero-extended vector is an exact eigenstate of the infinite system; containing the support and its interaction halo alone does not establish this identity. While we do not provide a comprehensive taxonomy of these localized states, we provide examples of localized eigenstates for the magnetic Hamiltonian \eqref{eq:magnetic_hamiltonian} when $B=0$ (the negative adjacency matrix, $H_0=-A$) for the vertex-based model and tile-based model in Fig.~\ref{fig:stampfli_socolar_local_eigen} and Fig.~\ref{fig:stampfli_socolar_face_local_eigen}, respectively. In the tile-based model, two faces are adjacent if they share an edge. See also \cite{FATK88,Damanik_Embree_Fillman_Mei_2024, Oktel_2021, Okt22, Maz23}.

\section{Algebraically Decaying Critical Modes}
Algebraically decaying eigenfunctions can be identified using large square truncations and verified using rectangular residual tests. Candidate modes are obtained from eigenvectors of the truncated operator $P_nHP_n^*$, where $n$ is the truncation size. To verify an eigenvector $\psi_m$ with energy $E_m$, normalized so that $\|\psi_m\|=1$, we compute the residual
$$
    \|r\|\ =\ \|(H-E_mI)(P_n^*\psi_m)\|\ =\ \|P_{f(n)}(H-E_mI)(P_n^*\psi_m)\|,
$$
where the last equality comes from the fact that $H$ has finite dispersion.

A small normalized residual certifies an approximate eigenvector of the full Hamiltonian and bounds its spectral distance by $\dist(E_m,\Sp(H))\leq\|r\|$. Monitoring this norm as the truncation grows quantifies spectral proximity. It does not by itself establish convergence to a particular infinite-volume eigenfunction or bulk localization, since the states may drift outward as the patch grows; their spatial profiles must also be checked.

\section{Generating 2-Dimensional Quasiperiodic Tilings}
Two standard approaches are used to construct two-dimensional quasicrystals: (1) the cut-and-project method, where a slice of a higher-dimensional periodic lattice is projected onto two dimensions, and (2) inflation rules, where prototiles (the alphabet) are recursively replaced by self-similar configurations of smaller tiles, analogous to substitution rules in one dimension.

Among the tilings considered here, the Rauzy tiling arises from a simple cut-and-project scheme \cite{Vidal_Mosseri_2001, Vidal_Mosseri_2004, noel_2016_rauzy}. Define the plane
$
E_{\parallel}=\{\mathbf{x}\in\mathbb{R}^3:\; \mathbf{x}\cdot(1,1,1)=0\}.
$
Let $\theta\approx1.839$ be the Pisot root of $x^3=x^2+x+1$, and consider the strip
\[
S=\Big\{\mathbf{x}\in\mathbb{Z}^3:\; 0\le \mathbf{n}\cdot \mathbf{x} \le \mathbf{n}\cdot \mathbf{1}\Big\},
\qquad \mathbf{n}=(1,\theta,\theta^2),\ \mathbf{1}=(1,1,1).
\]
The vertex set of the tiling is obtained by {orthogonally projecting} the
lattice points in $S$ onto the plane $E_{\parallel}$ (the plane perpendicular to $(1,1,1)$), along its normal. Edges are drawn between projections of nearest-neighbor
points in $\mathbb{Z}^3$. The resulting tiling consists solely of congruent rhombi, in contrast to Penrose, Ammann--Beenker, Stampfli, or Socolar tilings, which require multiple prototiles.

The Ammann--Beenker \cite{Damanik_Embree_Fillman_Mei_2024, abTilingsEncyclopedia}, Penrose (rhombi) \cite{Damanik_Embree_Fillman_Mei_2024, penroseTilingsEncyclopedia}, Socolar \cite{socolar_phd_1987, socolarTilingsEncyclopedia}, and Stampfli \cite{Hua_Chen_Zhou_Xu_2020, stampfliTilingsEncyclopedia} tilings are generated by inflation rules. The Stampfli tiling is the simplest case: each inflation is rotationally symmetric, leading to a highly symmetric growth process. The Ammann--Beenker and Penrose tilings are more subtle: their inflations are not rotationally invariant, and the precise substitution depends on the orientation of the original prototile. The Socolar tiling presents the most intricate structure, with eight inflation rules.

\section{Periodic-Supercell Approximation and A Posteriori Certification}

This section compares supercell eigenvalues with certified enclosures of the infinite-volume spectrum. Supercells are useful when rational cut-and-project approximants are available, but they do not by themselves provide an error scale relative to the aperiodic operator. For each supercell eigenvalue $\lambda$, the exact distance from the infinite quasiperiodic spectrum is
$
\sigma_{\inf}(H-\lambda I)=\dist(\lambda,\Sp(H))
$. We bound this distance from above using the finite rectangular residual $\Phi_n(\lambda,H)$. This a posteriori validation identifies the resolutions at which gap locations and box-counting estimates are reliable. We use a modified Ammann--Beenker tiling as a representative case where rational periodic approximants and magnetic boundary conditions can be constructed explicitly.
For details about the Ammann--Beenker supercell approximation summarized here (and related constructions), see, e.g., \cite{DMO89,Fuchs_Mosseri_Vidal_2018,Jagannathan_Duneau_2024}. 

\subsection{Definitions}
For a vector $z\in\mathbb{R}^4$, define the coordinate projections
$$
    \pi_{12}(z)=(z_1,z_2)^\top\in\mathbb{R}^2,\quad \pi_{34}(z)=(z_3,z_4)^\top\in\mathbb{R}^2,
$$
where $\pi_{12}$ extracts the period-lattice coordinates, and $\pi_{34}$ extracts the internal coordinates used in the cut-and-project scheme. Define the inflation matrix and its inverse:
\begin{align*}
M = \begin{pmatrix}
1 & 0 & 1 & -1 \\
0 & 1 & 1 & 1 \\
1 & 1 & 1 & 0 \\
-1 & 1 & 0 & 1
\end{pmatrix},\quad 
M^{-1} = \begin{pmatrix}
-1 & 0 & 1 & -1 \\
0 & -1 & 1 & 1 \\
1 & 1 & -1 & 0 \\
-1 & 1 & 0 & -1
\end{pmatrix}.
\end{align*}
For an inflation order $k\in\mathbb{N}$, set $A_k=M^{-k}$, and define the commensurate physical projection $P:\mathbb{R}^4\to\mathbb{R}^2$,
\begin{align*}
    &P = \begin{pmatrix}
\sqrt{2} & 0 & {1}/{\sqrt{2}} & -{1}/{\sqrt{2}} \\
0 & \sqrt{2} & {1}/{\sqrt{2}} & {1}/{\sqrt{2}}
\end{pmatrix}.
\end{align*}
The octonacci sequence $\{o_n\}_{n\geq 1}$ is defined by $o_1=1,o_2=2,o_n=o_{n-2}+2o_{n-1}$. For an order $k$ periodic approximation of the tiling, the period length is $L_k=\sqrt{2}o_{k+1}$, and the period-cell area is $L_k^2$, which is an integer.

\subsection{Generating the Periodic Approximants}

\paragraph{The Periodic Vertex Set} The internal acceptance window at level $k$ is defined by applying $A_k$ to the unit hypercube and projecting onto the last two coordinates,
$$
    W_k=\pi_{34}\left(A_k[0,1]^4\right)\subset\mathbb{R}^2.
$$
Equivalently, $W_k$ is the convex hull of the images of the 16 vertices of $[0,1]^4$ under $A_k$, followed by application of $\pi_{34}$. The internal lattice point set $B_k$ is then defined as the integer points lying inside $W_k$, 
$
    B_k=\{b\in\mathbb{Z}^2:b+\varepsilon\in W_k\},
$
where $\varepsilon=(10^{-6},2\times10^{-6})$ is a small generic displacement used to avoid ambiguity for the points lying exactly on the boundary of $W_k$. Each accepted internal point $b=(b_1,b_2)\in B_k$ is then embedded into $\mathbb{Z}^4$ as $z_b=(0,0,b_1,b_2)^\top$, and its unreduced physical embedding is 
$
    x_b=PM^kz_b\in\mathbb{R}^2.
$
Then the collection $\{x_b:b\in B_k\}$ is not yet restricted to a single period cell; it is a collection of representative points before reduction onto the period lattice. 

The period lattice is generated by the first two columns of $PM^k$, namely
$$
    T_k=PM^k R_{12}=(PM^ke_1,PM^ke_2)\in\mathbb{R}^{2\times 2},\qquad R_{12}=\begin{pmatrix}
        1&0\\ 0&1\\0&0\\0&0
    \end{pmatrix},
$$
where $e_1,e_2, e_3,e_4$ are the standard unit vectors of $\mathbb{R}^4$. In particular, for the commensurate projection above, this can be simplified to $T_k=L_kI_2$, where $I_2$ is the $2\times 2$ identity matrix. As such, the fundamental cell may be chosen as the square
$
    \Omega_k=[0,L_k)\times [0,L_k).
$
To reduce $x_b$ into $\Omega_k$, we first write it in period-lattice coordinates; $u_b=T_k^{-1}x_b\in\mathbb{R}^2$. Then $u_b$ is reduced to its fractional part,
$$
    \widehat{u}_b=u_b-q_b\in[0,1)^2,\qquad q_b=\lfloor u_b\rfloor\in\mathbb{Z}^2,
$$
where $\lfloor\cdot\rfloor$ is the componentwise floor. In the numerical implementation, coordinates within a tolerance $\delta=10^{-12}$ of an integer are snapped to that integer before applying the floor and taking the fractional part.

Finally, the vertex in the fundamental cell is then $r_b=T_k\widehat{u}_b\in\Omega_k$, giving the vertex set of the order-$k$ periodic approximation: 
$
    V_k=\{r_b:b\in B_k\}\subset\Omega_k.
$

\paragraph{Nearest-neighbor edges} The edges, $E_k$, of $V_k$ are inherited from the positive coordinate directions of the $\mathbb{Z}^4$ lattice. For each direction, $d\in\{1,2,3,4\}$, define
$
    \Delta_d=A_ke_d\in\mathbb{Z}^4.
$
Decompose $\Delta_d$ as $\lambda_d=\pi_{12}(\Delta_d)\in\mathbb{Z}^2$ and $\mu_d=\pi_{34}(\Delta_d)\in\mathbb{Z}^2$. For all $b\in B_k$, set $b'=b+\mu_d$. If $b'\notin B_k$, then no edge is generated. Otherwise, if $b'\in B_k$, then the corresponding vertices $(r_b,r_{b'})$ are connected. The corresponding periodic cell offset is
$
    n_{b,d}=\lambda_d+q_{b'}-q_b\in\mathbb{Z}^2.
$
If $n_{b,d}=0$, then the edge lies inside the chosen fundamental cell. Otherwise, the edge crosses the boundary of the fundamental cell.

\paragraph{Periodic Lifting of an Edge} To determine the magnetic phase, especially for the edges that cross the periodic cell boundary, we first have to identify each edge and lift it to suitable periodic images in the covering space. Let $r_i=(x_i,y_i)$ and $r_j=(x_j,y_j)$ be the corresponding coordinates of vertices $i$ and $j$. The two fundamental period vectors are $a_1=(L_k,0)$ and $a_2=(0,L_k)$. A possible lift is described by four binary coefficients $\epsilon_{1i},\epsilon_{2i},\epsilon_{1j},\epsilon_{2j} \in \{0,1\}$. Define the shifts
$$
    \tau_i=\epsilon_{1i}a_1+\epsilon_{2i}a_2,\quad \tau_j=\epsilon_{1j}a_1+\epsilon_{2j}a_2,
$$
and the lifted coordinates
$$
    R_i=r_i+\tau_i=(X_i,Y_i),\quad R_j=r_j+\tau_j=(X_j,Y_j).
$$
The admissible (minimal set of) lifting coefficients are searched for in the fixed ordered list
$$
    \mathcal{S}=(0,e_1,e_2,e_3,e_4,e_1+e_2,e_3+e_4,e_1+e_4,e_2+e_3).
$$
A quadruple in $\mathcal S$ is admissible for the directed edge $(i,j)$ if the lifted endpoints have one of the two allowed edge lengths, $\|R_j-R_i\|\in\{1,\sqrt{2}\}$. A valid periodic approximant edge will have at least one admissible lift. If more than one occurs, the fixed ordering of $\mathcal S$ gives a deterministic choice. Henceforth, we will denote the selected shifts by $\tau_i$ and $\tau_j$, and the corresponding lifted coordinates by $R_i$ and $R_j$.

\paragraph{Peierls Phase} For a magnetic field $B\in\mathbb{R}$, to ensure the Hamiltonian is independent of which periodic image was chosen, the magnetic Peierls phase picks up an extra term to ensure magnetic periodicity in the chosen gauge. Namely, for a directed edge $(i,j)\in E_k$, and $R_i=(X_i,Y_i)$, $R_j=(X_j,Y_j)$,
$$
    \phi_{ij}(B)=\pi B(X_i+X_j)(Y_j-Y_i)+2\pi B(\tau_{i,1}Y_i-\tau_{j,1}Y_j),
$$
where $\tau_{i,1}=L_k\epsilon_{1i}$ and $\tau_{j,1}=L_k\epsilon_{1j}$ are the first components of $\tau_i$ and $\tau_j$ respectively. Notably, when an edge is completely contained within a fundamental cell, then the selected lift has $\tau_i=\tau_j=0$, and $R_i=r_i,R_j=r_j$. The phase then reduces to the standard Peierls phase in the infinite tiling.

\paragraph{Magnetic Hamiltonian and Quantized Flux} The total magnetic flux through one fundamental cell is $B|\Omega_k|=BL_k^2=2Bo_{k+1}^2$. Magnetic periodicity requires this total flux to be an integer, and the sampled nonzero magnetic field values within one flux period are
$$
    \mathcal B_k=\bigg\{\frac{m}{L_k^2}\ ;\ m=1,2,\ldots, L_k^2-1\bigg\}.
$$
For each $B\in\mathcal B_k$, the magnetic Hamiltonian for the $k$-periodic approximation with periodic boundary conditions is given by
$$
    (H_k(B))_{jl}=\begin{cases}
        \exp(i\phi_{jl}(B)),\quad &(j,l)\in E_k;\\
        \exp(-i\phi_{lj}(B)), &(l,j)\in E_k;\\
        0,&\text{otherwise}.
    \end{cases}
$$
Thus $(H_k(B))_{lj}=\overline{(H_k(B))_{jl}}$. Then $H_k(B)$ is Hermitian, and its eigenvalues are real. These supercell eigenvalues belong to a single Bloch fiber; the full infinite periodic spectrum requires the union over boundary twists or quasimomenta.

\subsection{Verifying the Spectra}

Periodic supercell methods, when applicable, provide an alternative route to approximate the spectrum of the quasiperiodic magnetic Hamiltonian. However, to our knowledge, there is no known method to quantify how accurately these approximations capture the true quasiperiodic spectrum. Our method, therefore, provides a complementary tool for verifying the accuracy of the approximated spectrum. Concretely, for the periodic order $k$ and a fixed $B\in\mathcal{B}_k$, let $\Lambda_{k,B}$ be the set of eigenvalues of $H_k(B)$. The target error is $\max_{\lambda\in\Lambda_{k,B}}\sigma_{\inf}(H-\lambda I)$. We compute an upper bound by evaluating
$
\max_{\lambda\in\Lambda_{k,B}}\Phi_n(\lambda,H),
$
where $H$ is the Hamiltonian of the infinite quasiperiodic tiling. This is a one-sided certificate: it verifies that the supercell eigenvalues lie close to the infinite-volume spectrum. It does not, by itself, prove that every point of the infinite-volume spectrum is approximated by an eigenvalue of the finite supercell. The certified enclosures provide the complementary outer approximation needed for gap and dimension estimates.

\begin{figure}
    \centering
    \includegraphics[width=0.95\linewidth]{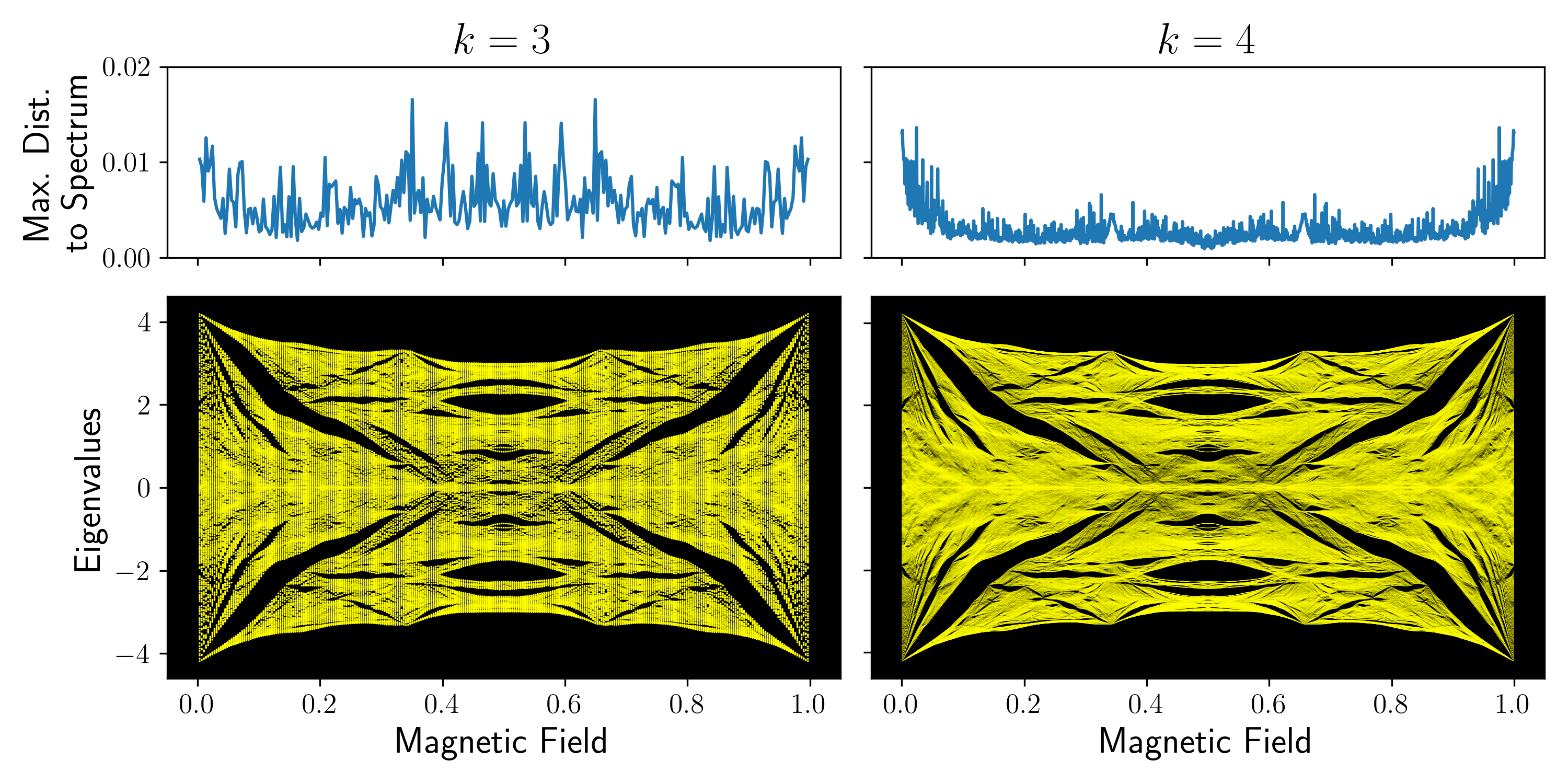}
    \caption{Magnetic supercell eigenvalues for the modified AB tiling periodic approximants for order $k=3$ (left) and $k=4$ (right). Bottom panels: eigenvalues (yellow) of the periodic tight-binding Hamiltonian $H_k(B)$ as a function of magnetic field $B$. Top panels: computed upper bound $\max_{\lambda\in\Lambda_{k,B}}\Phi_n(\lambda,H)$ on the maximum distance between the supercell eigenvalues of $H_k(B)$ and the spectrum of the Hamiltonian of the infinite quasiperiodic tiling, quantifying their proximity to the true quasiperiodic spectrum.}
    \label{fig:spec_modified_ab}
\end{figure}

The result can be seen in Fig.~\ref{fig:spec_modified_ab}. In these computations, increasing the approximant order $k$ decreases the computed upper bound on the maximum distance between the supercell eigenvalues and the true quasiperiodic spectrum, indicating improved agreement with the infinite-volume Hamiltonian. This error scale is crucial for spectral geometry: box-counting dimension and Lebesgue measure are sensitive to small gaps, so an apparently converged supercell picture does not by itself determine which gaps are intrinsic at a given mesh resolution.

Thus, supercells and certified enclosures play complementary roles: supercells can provide useful approximants when available, while the singular-value test supplies the missing certification relative to the infinite aperiodic operator. The limitations of relying on supercells alone include the following.
\begin{itemize}
    \item Dependence on a cut-and-project construction: Periodic supercells are typically built using rational approximants to the cut-and-project description of the tiling. This restricts their applicability to quasicrystals for which such a construction is explicit. For example, such approximants have been constructed for the Rauzy, Penrose, and modified Ammann--Beenker tilings \cite{noel_2016_rauzy, Fuchs_Mosseri_Vidal_2018}, whereas the Stampfli and Socolar tilings studied here are more naturally generated by inflation rules and, as far as we are aware, do not possess an equally standard periodic-supercell approximation.
    \item Commensurability constraints on the magnetic field: Periodicity imposes compatibility conditions between the magnetic field and the chosen supercell. In practice, the flux through the supercell must be rationally commensurate with the periodic boundary conditions, so only a restricted set of magnetic fluxes can be treated directly.
    \item Limited flexibility for more general Hamiltonians: Supercell methods are less straightforward for Hamiltonians beyond nearest-neighbor tight-binding models on a single quasicrystalline lattice. This includes models with coupled quasicrystalline layers (e.g., twisted bilayer Penrose), continuum-type interactions, or non-constant magnetic fields, such as those discussed in Fig.~11 of the End Matter.
\end{itemize}
These limitations thus motivate the use of a general approximation scheme that does not require periodic repetition of the quasicrystal.

\end{document}